\documentclass[preprint,11pt,a4paper]{elsarticle}

\usepackage[T1]{fontenc}
\usepackage{lmodern}
\usepackage{amsmath,amssymb,amsthm,mathtools,booktabs}
\usepackage{microtype}
\usepackage{etoolbox}
\usepackage{pict2e}
\usepackage{indentfirst}
\usepackage{xcolor}
\usepackage[a4paper,margin=22mm]{geometry}
\usepackage{hyperref}

\makeatletter
\def\rightharpoonfill@{\arrowfill@\relbar\relbar\rightharpoonup}
\newcommand\rbjt{\mathpalette{\overarrow@\rightharpoonfill@}}
\makeatother

\newcommand{\dist}{\operatorname{dist}}
\newcommand{\od}{\overrightarrow{\mathrm{diam}}}
\newcommand{\rad}{\operatorname{rad}}
\newcommand{\diam}{\operatorname{diam}}

\biboptions{numbers,sort&compress}

\hypersetup{
    unicode=true,
    bookmarksnumbered=true,
    colorlinks=true,
    linkcolor=blue,
    filecolor=blue,
    urlcolor=blue,
    citecolor=blue,
    pdftitle={Oriented diameter of graphs with diameter at least 22},
    pdfauthor={Ruilin Zheng and Yaojun Chen}
}

\newtheorem{theorem}{Theorem}[section]
\newtheorem{lemma}[theorem]{Lemma}

\newtheorem{corollary}[theorem]{Corollary}

\theoremstyle{definition}
\newtheorem{claim}{Claim}

\theoremstyle{remark}

\theoremstyle{plain}

\makeatletter
\renewenvironment{abstract}{%
  \global\setbox\absbox=\vbox\bgroup
  \hsize=\textwidth
  \noindent\hbox to \textwidth\bgroup\hfil
  \begin{minipage}{\dimexpr\textwidth-2\leftmargini\relax}
  \small\normalfont
  \setlength{\parindent}{1.5em}%
  \noindent\hbox to \linewidth{\hfil\textbf{Abstract}\hfil}%
  \par\medskip\indent\ignorespaces
}{%
  \par\end{minipage}\hfil\egroup
  \par\egroup
}

\patchcmd{\pprintMaketitle}{\hrule\vskip12pt}{\vskip12pt}{}{}
\patchcmd{\pprintMaketitle}{\hrule\vskip12pt}{\vskip12pt}{}{}
\makeatother

\renewenvironment{keyword}{%
  \def\sep{\unskip,\space}%
  \global\setbox\keybox=\vbox\bgroup
  \hsize=\textwidth
  \noindent\hbox to \textwidth\bgroup\hfil
  \begin{minipage}{\dimexpr\textwidth-2\leftmargini\relax}
  \small\normalfont
  \setlength{\parindent}{0pt}%
  \noindent\textbf{Keywords:}\quad\ignorespaces
}{%
  \par\end{minipage}\hfil\egroup
  \par\egroup
}

\begin{document}

\begin{frontmatter}

\title{Oriented diameter of graphs with diameter at least 22}

\author{Ruilin Zheng}
\ead{rlzhengmath@163.com}

\author{Yaojun Chen\corref{cor1}}
\ead{yaojunc@nju.edu.cn}

\cortext[cor1]{Corresponding author.}

\address{School of Mathematics, Nanjing University,
Nanjing 210093, China}

\begin{abstract}
The oriented diameter of a connected bridgeless graph is the minimum diameter among its strong orientations. Let $f(d)$ denote the maximum oriented diameter among all simple connected bridgeless graphs of diameter $d\ge 2$. In this paper, we prove that $f(d)=\lceil d^2/2\rceil+d$ for $d\ge22$.
\end{abstract}


\end{frontmatter}

\section{Introduction}
All graphs in this paper are finite and undirected unless an orientation has been specified. We allow parallel edges but no loops, and treat parallel edges as distinct edges. A graph is \emph{simple} if it has no parallel edges. For a connected graph $G$, the \emph{distance} $\dist_G(x,y)$ is the length of a shortest $x$--$y$ path, and its \emph{diameter} $\diam(G)$ is the maximum of these distances. An edge is a \emph{bridge} if its deletion increases the number of components, and a graph is \emph{bridgeless} if it has no bridge. An \emph{orientation} $\vec G$ of $G$ assigns a direction to each edge. In particular, parallel edges may receive opposite directions. The orientation $\vec G$ is \emph{strong} if every ordered pair of vertices can be joined by a directed path. In 1939, Robbins~\cite{Robbins} proved that a connected graph has a strong orientation if and only if it is bridgeless. For a strong orientation $\vec G$ of $G$, let $\dist_{\vec G}(x,y)$ be the length of a shortest directed path from $x$ to $y$, and let the \emph{directed diameter} $\diam(\vec G)$ be the maximum directed distance. The \emph{oriented diameter} of a connected bridgeless graph $G$ is $\od(G)=\min_{\vec G}\diam(\vec G)$, where the minimum is taken over all strong orientations $\vec G$ of $G$.

In view of Robbins' theorem, a natural question is how small the diameter of a strong orientation can be. In particular, can it be bounded in terms of the diameter of the underlying graph? Clearly, $\od(G)\ge\diam(G)$. Chv\'atal and Thomassen~\cite{CT} initiated the study of this question. For an integer $d\ge2$, let $f(d)$ be the smallest integer such that every simple connected bridgeless graph of diameter $d$ admits a strong orientation of diameter at most $f(d)$. Equivalently,
\[
 f(d)=\max\{\od(G):\diam(G)=d\text{ and }G\text{ is simple, connected and bridgeless}\}.
\]

In 1978, Chv\'atal and Thomassen~\cite{CT} proved that $\lceil d^2/2\rceil+d\le f(d)\le 2d^2+2d$. They obtained the lower bound by a construction and the upper bound by applying their radius theorem. Kwok, Liu and West~\cite[Section~2]{KLW} subsequently corrected the lower-bound construction for odd $d$. Thus $f(d)=\Theta(d^2)$, but the leading coefficients in the two bounds differ by a factor of four.

In 2021, Babu, Benson, Rajendraprasad and Vaka~\cite{Babu} improved the upper bound to $1.373d^2+6.971d-1$ for $d\ge8$. More recently, Ai, Lei and Ren~\cite{ALR} proved that $f(d)\le d^2+\lceil 11d/2\rceil-5$ for $d\ge3$. Subsequently, Ai, Feng, Lei and Ren~\cite{AFLR} and Chen, Lin, Wang and Zheng~\cite{CLWZ} independently obtained the bounds $f(d)\le d^2/2+7d$ and $f(d)\le\lceil d^2/2\rceil+6d$, respectively. These two results determined the coefficient of $d^2$. By combining the two approaches, Ai et al.~\cite{Ai} further proved that
\[
 \left\lceil\frac{d^2}{2}\right\rceil+d\le f(d)\le
 \left\lceil\frac{d^2}{2}\right\rceil+d+18\qquad(d\ge2).
\]

This determines both the quadratic and the linear terms of $f(d)$ and leaves a gap of at most $18$.

Alongside these general bounds, the exact values for small diameters have received considerable attention. Chv\'atal and Thomassen~\cite{CT} proved that $f(2)=6$. For diameter~$3$, Kwok, Liu and West~\cite{KLW} established $9\le f(3)\le11$, and Wang and Chen~\cite{WC} subsequently proved that $f(3)=9$. For diameter~$4$, Babu et al.~\cite{Babu} proved that $f(4)\le21$. Lin and You~\cite{LinYou2026} studied how this bound depends on the length of a shortest cycle through each edge. Lin, Wang and You~\cite{LinWangYou2026} improved the general upper bound to $18$, and Feng, Lei, Lian and Ren~\cite{FengEtAl2026} further reduced it to $16$. Thus $12\le f(4)\le16$.

For simple graphs, the oriented diameter has also been studied in terms of other graph parameters. Bounds involving the minimum degree were obtained by Bau and Dankelmann~\cite{BauDankelmann2015}, Surmacs~\cite{Surmacs2017} and Cochran and Wang~\cite{CochranWang2026}. Recently, Ai, Chen and Feng~\cite{ACF} proved a conjecture of Cochran and Wang by showing that every connected bridgeless graph of order $n$ and minimum degree $\delta\ge2$ satisfies $\od(G)\le 3n/(\delta+1)+10^{17}$. Dankelmann, Guo and Surmacs~\cite{DankelmannGuoSurmacs2018} considered the maximum degree, and Chen and Chang~\cite{ChenChang2023} considered both the maximum degree and the girth.

Let $\gamma(G)$ be the \emph{domination number} of $G$, that is, the minimum size of a vertex set such that every vertex outside it has a neighbour in it. Fomin, Matamala, Prisner and Rapaport~\cite{FominEtAl2004} proved that $\od(G)\le9\gamma(G)-5$. Kurz and L\"atsch~\cite{KurzLatsch2012} improved this bound to $4\gamma(G)$, and Wang and Chen~\cite{WangChen2025} established the sharp bound $\lceil(7\gamma(G)+1)/2\rceil$. Dankelmann, Morgan and Rivett-Carnac~\cite{DMR} considered connected domination and distance domination.

There is also an extensive literature on particular graph classes, including complete $k$-partite graphs for $k\ge2$~\cite{G,P,LS}, AT-free graphs~\cite{FominEtAl2004}, chordal graphs~\cite{FominMatamalaRapaport2004}, maximal outerplanar graphs~\cite{WangEtAl2021}, near triangulations~\cite{GeLiuWang2025} and triangulations~\cite{Liu2026,Wang}.

Since the lower bound of Chv\'atal and Thomassen is strict for $d=2,3$, it is natural to ask whether it is attained for all sufficiently large $d$. In this paper, we prove the following theorem.

\begin{theorem}\label{thm:main}
For every simple connected bridgeless graph $G$ of diameter $d\ge22$,
\[
 f(d)=\left\lceil\frac{d^2}{2}\right\rceil+d.
\]
\end{theorem}
We adapt the central subgraph construction introduced by Chen et al.~\cite{CLWZ} and refined by Ai et al.~\cite{Ai}. We choose a vertex $p$ and a vertex $q$ farthest from $p$, partition $V(G)$ according to the distances from $p$ and $q$, and construct a strongly oriented subgraph $H$ containing every edge between the two parts. The difficulty is that a directed path to $H$ and one from $H$ may together use the entire length allowed by Theorem~\ref{thm:main}, even before we join their endpoints in $H$. Our main observation is that a long directed path back to the root in an auxiliary graph restricts the lengths of \emph{undirected} paths leaving the corresponding component in $G$. Let $M$ bound the distances from the root in the auxiliary graph. Under the hypotheses of Lemma~\ref{lem:exit}, if the shortest candidate return path from some vertex has length $M(M+1)-f$, then some vertex $w$ of the component is at distance $M$ from a vertex $\xi$ outside it. Every path from $w$ that first leaves the component at a vertex other than $\xi$ has length at least $3M-1-f$. When $f\le M-1$, this lower bound is at least $2M$. We can then use Lemma~\ref{lem:replace} to choose a new farthest vertex $q$ and rebuild $H$. When $d=2r$ and the radius is $r+1$ or $r+2$, we apply the same observation at both ends of a long directed path. Let $\chi_s$ and $\chi_v$ denote the vertices playing the role of $\xi$ at the source and the target, respectively. We show that $\chi_s$ and $\chi_v$ are at distance four in $G$. Their positions allow us to choose a new reference vertex $p$ in the same way for both radii.

We finish this section with the notation used below. A path has no repeated vertex, whereas a walk may repeat vertices. The length of a path or walk is the number of its edges or arcs. We allow paths of length zero. Deleting a closed part of a walk does not increase its length. The \emph{eccentricity} of $x$ is $\operatorname{ecc}_G(x)=\max_y\dist_G(x,y)$. The \emph{radius} of $G$ is $\rho=\rad(G)=\min_x\operatorname{ecc}_G(x)$, and a vertex attaining this minimum is a \emph{centre}. An \emph{attachment} of a vertex set is a vertex outside it with a neighbour in the set. We write $(x)_+=\max\{x,0\}$.

Throughout the proof, $G$ satisfies the hypotheses of Theorem~\ref{thm:main}. We write $d=2r+\varepsilon$ with $\varepsilon\in\{0,1\}$, so $r\ge11$, and $B(d)=\lceil d^2/2\rceil+d$. Since two vertices can be joined through a centre, $d\le2\rho$. When $d=2r$ and $\rho=r$, the radius theorem of Chv\'atal and Thomassen (Theorem~\ref{thm:ct}) suffices. Already at $\rho=r+1$, it yields the bound $2(r+1)(r+2)$, which exceeds $B(d)$ by $4(r+1)$ for even $d$ and by $2(r+1)$ for odd $d$.

Sections~\ref{sec:core} and~\ref{sec:root} deal with the orientation of $H$ and the paths to and from $H$. Section~\ref{sec:exit} shows how a long directed path forces lower bounds on the lengths of paths leaving a component. To shorten both paths between a vertex and the root when the depth bound is $r$, Lemma~\ref{lem:transfer}(ii) requires $r-(d-\rho)\ge3$. This explains why we treat $\rho=r+1,r+2,r+3$ for odd $d$ in Section~\ref{sec:odd} and $\rho=r+1,r+2$ for even $d$ in Section~\ref{sec:even}. In these ranges we must control the actual points at which the paths meet $H$. Section~\ref{sec:final} completes the proof of Theorem~\ref{thm:main}.

\section{A central subgraph and its orientation}\label{sec:core}

In the proof of the bound $\lceil d^2/2\rceil+6d$, Chen et al.~\cite{CLWZ} constructed a strongly oriented subgraph containing every edge between two parts defined by distances. Here we need a bound for each ordered pair in this subgraph. We describe the construction of~\cite{Ai} with a choice of trees that we shall change later. Lemma~\ref{lem:core} constructs the subgraph, and Lemma~\ref{lem:join} bounds the lengths of the paths inside it.

Take a reference vertex $p$ of eccentricity $R=r+k$ with $k\ge1$, a farthest vertex $q$ and a shortest path $Q=Q_0\ldots Q_R$ from $p$ to $q$, called the \emph{axis}. Write $a(x)=\dist_G(p,x)$ and $b(x)=\dist_G(q,x)$. We use the same partition rule throughout. With $c=k-1$ and $\theta=c-1-r$, define
\[
 X=\{x:a(x)-b(x)\le\theta\},\qquad Y=V(G)\setminus X .
\]
An edge between the parts is a \emph{crossing edge}. Since $a(Q_i)-b(Q_i)=2i-R$, the only crossing on the axis is $Q_cQ_{c+1}$, called the \emph{critical edge}. We call the ordered pair $(Q_c,Q_{c+1})$ the \emph{critical pair}. For a crossing $f=xy$ with $x\in X$, write $m_f=a(x)+1+b(y)-R\ge0$ for the excess of the corresponding walk over $R$.

Assign weights $w=b-r-1$ on $X$ and $w=a-c-1$ on $Y$. By $a+b\ge R$ and the definition of the partition,
\[
 |a-c|\le w\quad(X),\qquad b-R\le w-c,\quad R-b\le w+c+1\quad(Y).
\]
In particular the weights are nonnegative. A vertex of weight zero in $X$ has $a=c$, and the first edge of a shortest path from it to $q$ enters $Y$. Similarly a vertex of weight zero in $Y$ crosses in one step towards $p$.

For $x\in X$ we have $a(x)\le d+\theta=R-2+\varepsilon$. Substitution in the formula for the excess yields $m_f\le d-1+\varepsilon$.

\begin{lemma}\label{lem:core}
Choose a shortest-path tree from $p$ containing $Q$. On $Y$ choose a tree directed towards $q$ containing the final segment of $Q$ in its natural order. There is a strongly oriented subgraph $H$ containing all crossing edges. Its intersection with $Q$ is a segment directed towards $p$. Its only arc from $Y$ to $X$ is $Q_{c+1}\to Q_c$. Every component of $G-V(H)$ and all its attachments lie in the same part.
\end{lemma}

\begin{proof}
A shortest path from $p$ to $x\in X$ stays in $X$, since $a-b$ never decreases along it. Similarly every shortest path from $y\in Y$ to $q$ stays in $Y$. Thus the required trees exist, initially with both trees formed by shortest paths. To include $Q$, choose predecessors on $Q$ first and at every other vertex choose a neighbour one layer nearer the root. We allow the second tree to change later.

For each noncritical crossing $f=xy$, let $Q_{\lambda_f}$ be the last axis vertex on the tree path from $p$ to $x$, and $Q_{\nu_f}$ the first on the tree path from $y$ to $q$. The two tree segments from $Q_{\lambda_f}$ to $x$ and from $y$ to $Q_{\nu_f}$, together with $xy$, form the \emph{supporting path} of $f$. They lie in different parts and have no internal axis vertex. Since $\lambda_f\le c<\nu_f$, directing the supporting path forwards and the intervening axis segment backwards produces a directed cycle containing $Q_{c+1}Q_c$.

A noncritical crossing exists, since otherwise the critical edge would be a bridge. Outside $Q$ the cycles use the same tree directions, and on $Q$ they all run backwards. Their union $H$, called the \emph{central subgraph}, is therefore strongly oriented. The axis segments have a common edge, so their union is a segment. No crossing edge has an endpoint outside $H$, proving the last assertion.
\end{proof}

For a vertex $y$ on a retained $Y$ tree path, let $\nu(y)$ be its first axis index and $\eta(y)$ the length of its tree path to $q$ minus $b(y)$, both measured before reversal. An axis vertex has its own index and zero excess. Suppose
\begin{equation}\label{eq:tree}
 0\le\eta(y)\le K,\qquad 2\nu(y)+\eta(y)\le T .
\end{equation}
Initially $K=0$ and $T=2R$ suffice. The factor two occurs because the part of the axis traversed backwards may also contribute to the forward length. For a noncritical crossing $f=xy$, its supporting path has length $m_f+\eta(y)+\nu_f-\lambda_f$. In particular, the cycle with the reversed critical edge deleted supplies a route of length
\begin{equation}\label{eq:critical}
 2(\nu_f-\lambda_f)+m_f+\eta(y)-1
 \quad\text{from }Q_c\text{ to }Q_{c+1}.
\end{equation}

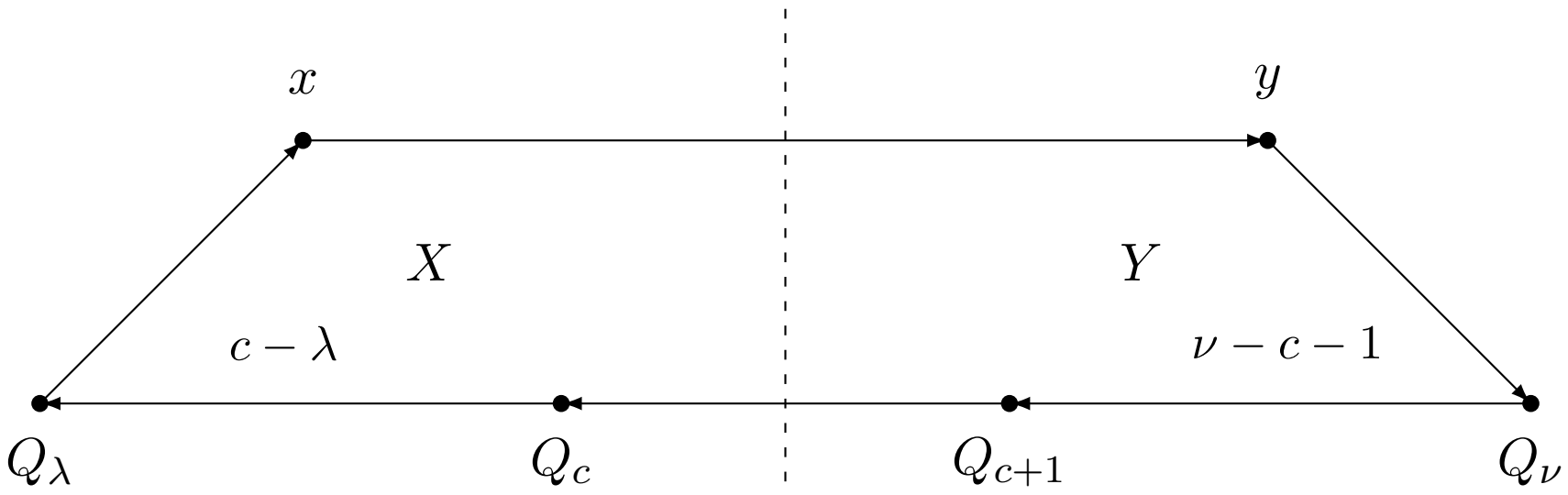
\begin{figure}[htb]
\centering
\setlength{\unitlength}{1pt}
\begin{picture}(350,103)
\thinlines
\multiput(175,4)(0,5){20}{\line(0,1){2}}
\put(22,20){\vector(1,1){54}}
\put(76,74){\vector(1,0){198}}
\put(274,74){\vector(1,-1){54}}
\put(328,20){\vector(-1,0){107}}
\put(221,20){\vector(-1,0){92}}
\put(129,20){\vector(-1,0){107}}
\put(22,20){\circle*{3.5}}\put(76,74){\circle*{3.5}}
\put(274,74){\circle*{3.5}}\put(328,20){\circle*{3.5}}
\put(129,20){\circle*{3.5}}\put(221,20){\circle*{3.5}}
\put(76,86){\makebox(0,0){$x$}}
\put(274,86){\makebox(0,0){$y$}}
\put(22,8){\makebox(0,0){$Q_\lambda$}}
\put(129,8){\makebox(0,0){$Q_c$}}
\put(221,8){\makebox(0,0){$Q_{c+1}$}}
\put(328,8){\makebox(0,0){$Q_\nu$}}
\put(102,49){\makebox(0,0){$X$}}
\put(248,49){\makebox(0,0){$Y$}}
\put(72,32){\makebox(0,0){\small$c-\lambda$}}
\put(278,32){\makebox(0,0){\small$\nu-c-1$}}
\end{picture}
\caption{The supporting path of $xy$ and the reversed axis segment. The sloping sides are tree paths. The labels above the two outer axis segments are their lengths. Deleting $Q_{c+1}\to Q_c$ leaves the route in \eqref{eq:critical}.}
\end{figure}

A separate estimate at each end will handle both parities. Write $W=d-1+\varepsilon$, the upper bound on the crossing excesses $m_f$. For vertices $u,v$ of $H$ define
\[
 \alpha(u)=\begin{cases}W&u\in X,\ w(u)>0,\\0&\text{otherwise},\end{cases}
 \qquad \beta(v)=\begin{cases}0&v\in X,\\1&v\in Y,\ w(v)=0,\\1+W+K&v\in Y,\ w(v)>0.\end{cases}
\]

\begin{lemma}\label{lem:join}
Under \eqref{eq:tree}, the directed distance in $H$ from $u$ to $v$ is at most
\[
 w(u)+\alpha(u)+T+w(v)+\beta(v)
\]
unless $(u,v)=(Q_c,Q_{c+1})$, when we use \eqref{eq:critical}. For $u\in X$ we may replace $w(u)$ by $c-a(u)$, and for $v\in X$ we may replace $w(v)$ by $a(v)-c$. Both improvements may be used together.
\end{lemma}
\begin{proof}
\emph{Reaching the reversed segment.}
For any $Q_j$ on this segment with $j\le c$, we can go from $u$ to some $Q_i$, $i\ge j$, then back along the axis to $Q_j$. We claim that the first part can be chosen of length at most
\[
 w(u)+\alpha(u)-c+i+e+2j,\qquad 0\le e\le K,\quad 2i+e\le T .
\]
Indeed, from $u\in Y$ follow the tree with $i=\nu(u)$ and $e=\eta(u)$. This takes $b(u)-R+i+e\le w(u)-c+i+e$ steps. From $u\in X$ off the axis follow a support through $u$ with $i=\nu_f$, $e=\eta(y_f)$, where $y_f$ is the $Y$ end of $f$. Subtracting $a(u)-\lambda_f$ from the supporting length yields $m_f+i+e-a(u)$. At weight zero choose as $f$ the first edge towards $q$ on a shortest path, so $m_f=0$. Thus $m_f+i+e-a(u)\le(c-a(u))+\alpha(u)-c+i+e$, proving the improvement at the source as well.

If $u=Q_h$ with $h\le c$ and $h\ge j$, take $i=h,e=0$, since $w(u)=c-h$. If $h<j$, then $\alpha(u)=W$. Some support starts at $\lambda_f\le h$ since $Q_h$ lies on the retained segment. Go back to its start and follow it to $Q_i$. This takes $m_f+i+e-h+2(h-\lambda_f)$ steps, as required since $h<j$. Only the direct choice $i=h$ can have $i\le c$.

\emph{Reaching the target.}
For $v\in X$, take the last axis vertex $Q_j$ on its tree path from $p$. From $Q_j$ we need $a(v)-j\le w(v)+c-j$ steps. For $v\in Y$ off the axis choose a support $g$ through $v$ and take $j=\lambda_g$. The length from $Q_j$ to $v$ is
\[
 m_g+\eta(y_g)-\eta(v)+R-b(v)-j\le W+K+w(v)+c+1-j .
\]
At weight zero choose as $g$ the edge to $v$ from its predecessor in the $p$ tree. The length is then $c+1-j$. Thus in both parts we need at most $w(v)+\beta(v)+c-j$ steps from $Q_j$. Adding the first part and the $i-j$ steps backwards proves the bound since $2i+e\le T$.

Finally let $v=Q_l$ with $l>c$. Choose a support $g$ with $\nu_g\ge l$, take $j=\lambda_g$ and choose $i$ as above. If $i\ge l$, stop at $Q_l$ on the way back. This suffices since $2j\le2l$ and $w(v)+\beta(v)\ge l-c$. If $i<l$, the support from $Q_j$ followed by the reversed segment to $Q_l$ costs at most $W+T-j-l$ steps. Adding the preceding two parts bounds the total by
\[
 w(u)+\alpha(u)-c+2i+e+W+T-l .
\]
For $l>c+1$ use $2i+e\le2l+K$ and $w(v)+\beta(v)=l-c+W+K$. For $l=c+1$ we have $u=Q_i$ and $i<c$ since the critical pair is excluded. Now $\alpha(u)=W$, and going directly back to $Q_j$ before taking the support costs in total at most $i-j+W+T-j-l\le W+T$.
\end{proof}

The route in \eqref{eq:critical} may be long. Our initial choice of a centre and a farthest vertex ensures that at least one noncritical crossing has small excess, with one exception that we handle in Section~\ref{sec:final}.

\begin{lemma}\label{lem:choice}
If $R=\rho=r+k$ with $k\ge1$, we can choose a centre $p$, a farthest vertex $q$, and an axis so that some noncritical crossing satisfies $m\le r+\varepsilon$ and its support can be made to start at $p$ by the choice of the $p$ tree. If $d$ is odd and $k=1$, there is one alternative. There is an edge such that every vertex has distance at most $r$ from at least one of its endpoints.
\end{lemma}
\begin{proof}
Start with any centre $p$, a farthest vertex $q$ and an axis $Q$ and write $u=Q_1$. Suppose first that some farthest vertex $z$ of $p$ has $\dist_G(u,z)\ge R$. A shortest $p$--$z$ path $Z$ meets $Q$ only at $p$, since a meeting at $Q_i$ with $i\ge1$ would give distance at most $i-1+R-i$ from $u$ to $z$. A shortest $q$--$z$ path avoids $Q_c$ and $Z_c$. Indeed, the sum of the two endpoint distances at either vertex is at least $2(R-c)=2r+2>d$. A middle vertex $w$ of this path is within $r+\varepsilon$ of both ends. On a shortest $p$--$w$ path replace the prefix up to its last meeting with $Q\cup Z$ by the corresponding axis segment. Since the axes meet only at $p$, we may retain the other axis, which meets this path only at $p$.

Otherwise all farthest vertices of $p$ are at distance $R-1$ from $u$. The remaining vertices are within $R$ of $u$, so $u$ is a centre. In the odd case $k=1$, the edge $pu$ has the asserted property. In the other cases choose $z$ at distance $R$ from $u$. Then $\dist_G(p,z)=R-1$, since $z$ cannot be farthest from $p$. Take an axis $Z$ from $u$ through $p$ to $z$. If $c\ge1$, the sum of the distances from $Q_c$ to $q,z$ is at least $(R-c)+(R-c+1)=2r+3$, using $\dist_G(u,Q_c)=c-1$. The same argument applies to $Z_c$. For $c=0$ the sum is $2R-1>d$. Again take a middle vertex $w$ of a shortest $q$--$z$ path. Choose the nearer of $p,u$ to $w$, breaking ties arbitrarily. A shortest path from it to $w$ meets its axis only at the start. Otherwise the other centre, at index one, could reach $w$ in one fewer step.

Rename the chosen data $p,q,Q$. In both cases the chosen path to $w$ and the axis fit in one shortest-path tree from $p$. Also $w\ne Q_c$ and $b(w)\le r+\varepsilon$. If $w\in Y$, the first crossing on the chosen $p$--$w$ path has $m\le a(w)+b(w)-R\le r+\varepsilon$. If $w\in X$, necessarily $\varepsilon=1$ and $b(w)=r+1$. Its next edge towards $q$ crosses with $m=a(w)-c=0$ and is noncritical.
\end{proof}

We next choose one tree to control all connections. Rooting a shortest-path tree at an earlier axis vertex will also let us keep a short route around the critical edge.

\begin{lemma}\label{lem:tree}
Let $\xi=Q_P$ be an attachment of $U$ and let $U$ contain the axis after $\xi$. Write $M=R-P$. Suppose $a(x)-M-\dist_G(\xi,x)>\theta$ on $U$ and its attachments and $M+\dist_G(\xi,x)\le b(x)+e$ outside $U$, where $e\ge0$. For any $c+1\le h\le P$, a shortest-path tree in $G[Y]$ towards $Q_h$ containing the axis segment in $Y$ yields a tree in Lemma~\ref{lem:core} satisfying \eqref{eq:tree} with
\[
 T=2P+e,\qquad K=2(P-h)+e .
\]
\end{lemma}
\begin{proof}
Since $b(x)\le M+\dist_G(\xi,x)$, the set $U$ and all its attachments lie in $Y$. In particular every crossing endpoint $y\in Y$ lies outside $U$. On a shortest $y$--$q$ path take the last vertex $z$ outside $U$. This path stays in $Y$. From $z$ we may follow a shortest path to $\xi$ within $Y$, since $a(x)-\dist_G(\xi,x)$ cannot decrease on the way. Thus $M+\dist_G(\xi,z)\le b(z)+e$ yields
$\dist_{G[Y]}(y,Q_h)\le b(y)-M+e+P-h$.

Such a tree exists since $G[Y]$ is connected and both parts of the axis from $Q_h$ are shortest. Follow the tree to the first axis vertex $Q_\nu$ and then follow the axis to $q$. This defines a tree towards $q$ since each off-axis vertex has one successor and reaches the axis. The first segment has length $b(y)+\eta(y)-(R-\nu)$. In the original tree, another $|\nu-h|$ edges reach $Q_h$. Substituting in the preceding bound gives
$\eta(y)+2(\nu-h)_+\le2(P-h)+e$.
This implies both inequalities. Before reaching the axis, $\nu$ stays fixed and $\eta$ cannot increase. The retained axis indices are bounded by the largest $\nu$ at a crossing, so the bounds hold throughout.
\end{proof}

\section{Paths to and from the central subgraph}\label{sec:root}

Consider a component of $G-V(H)$. If we identify all its attachments, a path back to the resulting root does not record the cost of continuing through $H$. Instead we use the weights of Section~\ref{sec:core} as lengths of paths to the root. Lemma~\ref{lem:aux} explains how these lengths cancel when we restore the attachments. Lemma~\ref{lem:rooted} constructs the orientations we need.

Let $J$ be a connected bridgeless multigraph with root $o$ and no loops. The \emph{depth} of $x$ is $\dist_J(o,x)$. At each of certain vertices $s\ne o$, called \emph{positive attachments}, we distinguish two edge-disjoint shortest $o$--$s$ paths, called \emph{arms}. Their internal vertices belong to no other arm and have degree two. If all arms have length one, $J$ is a \emph{unit graph}. Edges outside the arms are \emph{ordinary}, as are all vertices except $o$ and the interiors of arms. A \emph{real path} uses ordinary edges and avoids $o$.

A directed path from $o$ to $x$ is an \emph{input} at $x$, and one from $x$ to $o$ is a \emph{return}. At an ordinary vertex such a directed path is \emph{positive} if it uses an arm, and \emph{zero} otherwise. In applications $o$ may represent several identified vertices called \emph{zero attachments}. Each ordinary root edge records its actual endpoint before identification. To restore a zero path use the vertex recorded on the first edge of an input or the last edge of a return. To restore a positive path delete its arm and use the endpoint of that arm. We also call an attachment a \emph{gate}.

\begin{lemma}\label{lem:aux}
For each component of $G-V(H)$ retain all internal edges and all edges to its attachments. Identify the attachments of weight zero with a root, adding the root if necessary. Join each positive attachment $s$ to the root by two paths of length $w(s)$ with new, pairwise distinct internal vertices. These paths will be the arms. This graph is connected and bridgeless, and each ordinary vertex has depth equal to its weight. The root eccentricity is at most $r-1+\varepsilon$ on $X$ and $r$ on $Y$.

Orient each rooted graph strongly and keep its directions on the original edges. For any ordered pair of vertices of $G$, suppose the return at the source and the input at the target have lengths $n_1,n_2$ before restoration and gates $u,v$, respectively. A vertex of $H$ uses itself as gate and its weight as length. Count this length as positive or zero according to the weight. Unless $(u,v)=(Q_c,Q_{c+1})$, the directed distance is at most
\begin{equation}\label{eq:sum}
 \bigl(n_1+\alpha(u)\bigr)+T+\bigl(n_2+\beta(v)\bigr).
\end{equation}
For the critical pair add the length in \eqref{eq:critical} to $n_1+n_2$.
\end{lemma}
\begin{proof}
Every vertex of weight zero is an endpoint of a crossing, hence belongs to $H$. Each arm pair forms a cycle. If a retained edge were a bridge, the component cut off from the root would have no attachment, since each attachment is the root or has two arms to it. The same edge would be a bridge of $G$, a contradiction.

Extend the weights from zero at the root by unit increments along the arms. Weights differ by at most one along each edge, so depth is at least weight. From an outside vertex in $X$ follow a shortest path towards $q$ up to its first vertex in $H$. This segment stays in $X$ since $H$ contains all crossings, and weight decreases by one at each step. Appending the arm at the gate attains the lower bound. In $Y$ use a shortest path to $p$ instead. Each arm endpoint attains the bound along its arm. The depth on $X$ is at most $d-r-1=r-1+\varepsilon$ and that on $Y$ at most $R-k=r$.

Removing the arms or reading the original endpoints of ordinary root edges leaves lengths $n_1-w(u)$ and $n_2-w(v)$. Adding the bound of Lemma~\ref{lem:join} proves \eqref{eq:sum}. Both critical gates have weight zero. The outside components use disjoint edge sets, so all these walks lie in the same orientation. Unused edges may be directed arbitrarily.
\end{proof}

We need to know more than the length of a path to the root. In particular we must know whether the path uses an arm. We adapt the two rooted orientations used by Ai et al.~\cite[Lemma~3.3]{Ai} to prove the upper bound $B(d)+18$. The choice of branches below will allow us to compare several paths within one orientation.

In a shortest-path tree rooted at $o$, group the ordinary vertices according to the first ordinary vertex on their tree path from $o$. Each group is a \emph{branch}. It is a \emph{main branch} if reached by an arm and an \emph{ordinary branch} if reached by an ordinary root edge. We colour these branches red or blue. In $\mathcal H$ all neighbours of an ordinary red branch are blue. This helps us bound returns. In $\mathcal C^*$ we isolate the blue branches from one another and make every depth drop by exactly one at the first step. Write
\[
 A_n=n(n+1),\qquad F_n=n(n-1)+1,\qquad W_n(w)=n+(n-w)^2\quad(1\le w\le n).
\]
The \emph{saving} or \emph{deficit} from a bound is that bound minus the length of the selected path.

\begin{lemma}\label{lem:rooted}
If $\operatorname{ecc}_J(o)\le n$, each of the constructions $\mathcal H$ and $\mathcal C^*$ below yields a strong orientation with a selected input and return of length at most $A_n$ at each ordinary vertex. In each orientation the following properties hold.
\begin{enumerate}
\item Whenever a shortest root path to an ordinary vertex can begin with an arm, its tree path does so. Main branches are red. In $\mathcal H$ both directions in main branches have length at most $F_n$, and returns in ordinary branches are zero.
\item Blue returns and, in $\mathcal C^*$, all red inputs have length at most $F_n$.
\item A selected positive return through an arm of length $w$ has length at most $W_n(w)\le F_n$.
\end{enumerate}
\end{lemma}
\begin{proof}
We induct on $n$. At $n=0$ only the root occurs. We may work on each component of $J-o$ together with $o$ separately, using its actual root eccentricity since the bounds are nondecreasing in $n$. Indeed, a cycle visits $o$ at most once, so each such subgraph is bridgeless, contains complete arm pairs and preserves root distances.

\emph{The tree and the core.}
For each pair choose one arm as the tree path to its endpoint. Along both arms take the preceding vertex as parent of each interior vertex. For other vertices choose parents in order of increasing depth among neighbours one level nearer $o$, preferring a tree route beginning with an arm. To see the priority in (i), follow a shortest path beginning with an arm. At each step after this arm the predecessor already has a tree path beginning with an arm, by induction on depth.

Two distinct branches are adjacent if an edge joins them. Colour the main branches red. In $\mathcal H$, among ordinary branches having a neighbour but no main neighbour choose a maximal pairwise nonadjacent family and colour it red. Colour the rest blue. In $\mathcal C^*$ choose a maximal pairwise nonadjacent family of ordinary branches, colour it blue and colour the rest red. Thus ordinary red branches in $\mathcal H$ have only blue neighbours, and blue branches in $\mathcal C^*$ have only red neighbours. In either case maximality ensures that each nonisolated ordinary branch has a neighbour of the other colour. An isolated ordinary branch is blue. Its only edges to the rest of $J$ join its first vertex to $o$, so there are at least two.

Form the \emph{core} $A$ from all arm pairs, all red--blue edges with both tree paths to $o$, and a pair of parallel root edges in each isolated blue branch, including its tree edge. On the retained tree paths direct edges away from $o$ in red branches and towards $o$ in blue branches. Direct red--blue edges from red to blue. In each pair of arms or parallel edges use opposite directions, outwards on the chosen tree arm and inwards on the chosen blue tree edge. These choices agree and form a union of directed cycles through $o$. In particular $A$ is strong and contains every root neighbour. Include all other edges between its vertices. At the first vertex of each ordinary branch direct every extra root edge opposite to the tree edge. The remaining core edges may be directed arbitrarily.

At an ordinary core vertex of depth $h\ge1$ the tree direction costs $h$. This is the input on red and the return on blue. In the opposite direction a supporting cycle costs at most $(n-h)+1+n=2n+1-h$. At an arm endpoint use its two arms, and at the first vertex of an isolated blue branch use its two parallel edges. Thus both lengths are at most $2n\le A_n$. In a main branch a vertex beyond its arm endpoint has $h\ge2$, so both lengths are at most $2n-1\le F_n$. At the endpoint $h\le n\le W_n(h)$. Every return along a red--blue crossing ends on an ordinary blue root edge.

At each ordinary red first vertex $\tau$ keep as \emph{basic continuations} every extra edge to $o$ and every route down its red tree to a crossing $ab$, across from red $a$ to blue $b$, and then up the blue tree to $o$. Each such crossing supplies a return of length $\dist_J(o,a)+\dist_J(o,b)$, since the first segment has length $\dist_J(o,a)-1$.

\emph{The smaller rooted graphs.}
For an \emph{exterior component} $U$ of $J-V(A)$ retain all edges in $U$ and all edges to its attachments $S$ in $A$. Since $A$ contains every root neighbour and arm, $U\cup S$ consists of ordinary vertices. All have one colour since every red--blue edge lies in $A$. In $\mathcal H$ they therefore lie in main branches, in blue branches or in one ordinary red branch. In $\mathcal C^*$ a blue $U\cup S$ lies in one blue branch, while a red one may meet both main and ordinary branches.

In a \emph{full-arm child}, identify the attachments of depth one with a new root, creating it separately if necessary. Join each remaining attachment of depth $h$ to this root by two new arms of length $h-1$. Every retained vertex of depth $z$ in the parent $J$ now has depth exactly $z-1$. Indeed, the old depths minus one, extended along the arms by unit increments, vanish at the root and change by at most one per edge. For equality, follow the old tree up to the first attachment and then use its prescribed connection to the new root.

In an ordinary red branch we may use a \emph{unit child} instead, shortening all new arms to length one. Here the only possible depth-one attachment of the parent is the first vertex $\tau$ of that branch. The depth of each retained vertex drops by at least one. Both children have root eccentricity at most $n-1$ and all new arms are shortest paths. They are connected and bridgeless. Indeed, the two arms of each new pair form a cycle. If a retained edge were a bridge, its side away from the new root would contain no attachment and would have only that edge to the rest of $J$.

Use a full-arm child in $\mathcal C^*$, and also in $\mathcal H$ except on ordinary red branches, where we use a unit child. In either construction apply $\mathcal H$ to each child. Reverse the resulting orientation for blue $U$, so a child return becomes an input. Distinct children share no retained edges.

\emph{Restoration and choice of paths.}
Complete the choices in each child first. At the actual attachment of its selected path append the corresponding core path, or prepend it for an input. In $\mathcal H$ admit every basic continuation for a return at an ordinary red first vertex $\tau$ or after a zero child return to $\tau$. In $\mathcal C^*$ admit all inputs to a blue first vertex along an extra parallel root edge or down a red tree, across to this branch and up the blue tree. Any may precede a reversed child return starting there. At each vertex $x$ select a shortest candidate in each direction, breaking ties arbitrarily. In $\mathcal H$ write $Q(x)$ for this minimum return length. Thus a red return and a blue input outside $A$ use a minimum child return before reversal. In particular, if the selected child return from $x$ has length $q$ and reaches $\tau$, then $Q(x)\le q+\ell$ for every basic continuation of length $\ell$ at $\tau$. Deleting closed portions of a restored walk preserves the parent root edge, since the root occurs only at its prescribed end. A complete arm there also survives since its interiors are private.

If the attachment has parent depth $h$, subtract the removed arm length $h-1$ for a full-arm child or $\min\{1,h-1\}$ for a unit child. Subtracting from $h$ in the tree direction leaves at most one or $n-1$, respectively, since an exterior component requires $n\ge2$. In the opposite direction the increase is at most $2n+1-h$ and at most $2n-2$ when $h\ge2$. Consequently every length is at most $A_{n-1}+2n=A_n$, and the tree direction for a full-arm child costs at most $A_{n-1}+1=F_n$. This proves (ii). In $\mathcal H$ returns in ordinary branches end along a blue tree or an ordinary edge to $o$.

If a red return comes from a positive child return, $h\ge2$, so the length is at most $F_{n-1}+2n-2=F_n$. In a main branch of $\mathcal H$ a zero child return ends at a unit arm endpoint. Appending this arm costs exactly one, so the result has length at most $A_{n-1}+1=F_n$. This completes (i).

In either construction a positive return from outside the core must be restored at the endpoint of the arm used, since returns across a red--blue edge are zero. For $w=1$ the child return is zero and appending the arm gives length at most $A_{n-1}+1=W_n(1)$. For $w\ge2$ the child uses an arm of length $w-1$ at the same endpoint. In each case the net increase is exactly one since the new arm has no interior vertex on the retained path. Thus in the second case the length is at most $W_{n-1}(w-1)+1=W_n(w)$, proving (iii). All vertices can now reach $o$ and be reached from it, including arm interiors on their directed cycles.
\end{proof}

When $o$ has a single neighbour, the core consists of these two vertices with parallel edges, and each child has only this neighbour as attachment. Both directions cost at most $A_{n-1}+1=F_n$. If $J$ represents a component in $G$ with all exits recorded, so does each child. Every old positive attachment and every neighbour of an old zero attachment belongs to the core, so no exterior component loses an exit through an earlier identification.

The following comparison saves one step at a positive attachment.
\begin{lemma}\label{lem:rules}
In $\mathcal H$ let $\tau$ be the first vertex of an ordinary red branch. If a real path of length $m$ joins $\tau$ to a vertex $s$ of depth $j$ outside the branch, a crossing of that branch supplies a return from $\tau$ of length at most $m+j$. If $s$ is a positive attachment, the bound is $m+j-1$, in particular $m$ in a unit graph.
\end{lemma}
\begin{proof}
Let $ab$ be the first edge of the path leaving the branch, with $b$ at position $i$ from $\tau$. Then $b$ is blue, and $o\tau$ followed by the prefix to $a$ shows that $\dist_J(o,a)\le i$. A shortest root path to $s$ followed by the reversed suffix to $b$ shows that $\dist_J(o,b)\le j+m-i$. When $s$ is positive we can start with its arm. Equality would then force $b$ into a main branch, so $\dist_J(o,b)\le j+m-i-1$. Adding the two depth bounds proves both estimates.
\end{proof}

The next lemma explains why we keep blue branches pairwise nonadjacent in $\mathcal C^*$. A long input restricts short walks in the original graph. We use this restriction at small radii in both parities.

\begin{lemma}\label{lem:blue}
Use $\mathcal C^*$ in a rooted graph of Lemma~\ref{lem:aux} with root eccentricity at most $n\ge11$. Suppose the selected input at an outside vertex $y$ has length $A_n-f$ with $f\le9$. Then $y$ lies outside the core, and its component there and all its attachments belong to a single blue branch $\mathcal B$. The first vertex $s$ of this branch has just one edge to the root. Let $g$ be the actual zero attachment on that edge. Every walk in $G$ from $s$ avoiding $g$ of length at most $l$ stays in $\mathcal B$ whenever $2l+1<2n-f$.
\end{lemma}
\begin{proof}
Since $A_n-f>\max\{2n,F_n\}$, Lemma~\ref{lem:rooted} places $y$ outside the core in a blue branch. No two blue branches are adjacent, so the whole component and its attachments lie in $\mathcal B$. A positive child return would restore within $F_{n-1}+2n-2=F_n$. Thus restoration is at $s$, the only vertex of depth one in this branch. The child return costs at most $A_{n-1}$ and every candidate input at $s$ may precede its reversal. Hence each such input costs at least $2n-f$. This rules out an extra parallel root edge.

Suppose the walk first leaves the branch along $xz$ at step $i\le l$. The vertex $z$ cannot be a zero attachment since only $s$ can have such a neighbour. As the branch contains no positive attachment and every exit is recorded, $z$ is red, possibly a positive attachment. The root edge followed by the initial part of the walk bounds the depths of $x,z$ by $i,i+1$, respectively. Following the red tree to $z$, crossing to $x$ and following the blue tree to $s$ produces a candidate input of length at most $(i+1)+1+(i-1)=2i+1$, a contradiction.
\end{proof}

\section{Long returns and the first exit from a component}\label{sec:exit}

Ai et al.~\cite[Lemmas~5.1 and~5.2]{Ai} used a long directed return to find a new farthest vertex. We seek one vertex from which every path leaving a component is long, unless it first leaves at a specified attachment. For this we keep the actual length of the return in the child. Its deficit will cancel the loss in the estimate for leaving the child.

For a connected vertex set $U\subsetneq V(G)$, a \emph{first-exit path} from $w\in U$ is a path to an attachment of $U$ whose vertices except the last belong to $U$. To form the unit graph $J$ on $U$, retain all edges inside $U$ and all edges to its attachments. At most one attachment, denoted by $\xi$ when present, is identified with the root. Each other attachment receives two unit arms. This graph is connected, and a bridge would separate a set with no attachment from the root, so it would also be a bridge in $G$. We use $\mathcal H$ and write $Q(y)$ for the minimum return length as in Section~\ref{sec:root}.

We now choose one vertex $w$ for all the positive attachments. It need not be the vertex $y$ with the long directed return.
\begin{lemma}\label{lem:exit}
Let $M\ge1$ be an integer bounding the root eccentricity of the unit graph on $U$. If $Q(y)\ge A_M-f$ for some $y\in U$ and some integer $0\le f\le2M-2$, then the zero attachment $\xi$ exists. There is a vertex $w\in U$ of depth $M$ with $\dist_G(w,\xi)=M$ such that a shortest $w$--$\xi$ path has all internal vertices in $U$ and every first-exit path from $w$ to any other attachment has length at least $3M-1-f$.
\end{lemma}

To prove Lemma~\ref{lem:exit}, we first bound the lengths of paths leaving $U$ in terms of the lengths of paths leaving a smaller component $V$ inside $U$.
\begin{lemma}\label{lem:lift}
Suppose the unit graph on $U$ has root eccentricity $M$. Let $V$ be an exterior component in an ordinary red branch whose first vertex $\tau$ is a zero attachment of $V$. Suppose $y\in V$ satisfies $Q(y)\ge A_M-f$ and the selected minimum child return at $y$ is zero, of length $A_{M-1}-f_1$. Let $w\in V$ have child depth $M-1$. If every first-exit path from $w$ to a positive child attachment has length at least $b$, then $w$ has parent depth $M$ and every first-exit path from $w$ to a positive parent attachment has length at least
\begin{equation}\label{eq:lift}
 \min\{3M-1+f_1,\ M+1+b+f_1\}-f .
\end{equation}
\end{lemma}
\begin{proof}
The parent depth is at least the child depth plus one and at most $M$. Consider a first-exit path from $w$ to a positive parent attachment $s$. Let $e$ be its first vertex outside $V$, and let $\ell,k$ be the lengths before and after $e$. Prepend to the suffix the tree path from $\tau$ to $e$, of length $h\le M-1$ in the same ordinary red branch. The resulting walk avoids the parent root. Deleting closed portions and applying Lemma~\ref{lem:rules}, we obtain a continuation from $\tau$ to the parent root of length at most $h+k$. It can follow the specified child return, so
\[
 A_M-f\le Q(y)\le A_{M-1}-f_1+h+k,\qquad
 \ell+k\ge 2M-f+f_1+\ell-h.
\]
If $e=\tau$, then $h=0$ and $\ell\ge M-1$ by child depth. Otherwise $\ell\ge b$ and $h\le M-1$. These bounds prove \eqref{eq:lift}.
\end{proof}

\begin{proof}[Proof of Lemma~\ref{lem:exit}]
We induct on $M$. Since
\[
 Q(y)\ge A_M-2M+2=F_M+1=2M+(M-1)(M-2),
\]
the root eccentricity is $M$ and $y$ belongs to an ordinary red branch by Lemma~\ref{lem:rooted}. Indeed $A_{M-1}<F_M+1$, and a blue return, a return in a main branch or a return when the root has only one distinct neighbour costs at most $F_M$. The first vertex $\tau$ of this branch is joined to the root by an ordinary edge, so $\xi$ exists.

If $y$ is outside the core, let $V$ be its exterior component, $q\le M-1$ the child root eccentricity and $Q_1$ the child minimum at $y$. This child is the unit graph on $V$. In fact, all edges leaving $V$ are retained, since every neighbour of the parent root is in the core and the ordinary red branch has no edge to a main branch. If the selected minimum child return were positive, it would restore within $F_M$. Hence it is zero and ends at $\tau$ on restoration. In particular $Q(y)\le Q_1+k$ for the length $k$ of \emph{any} basic continuation at $\tau$.

\emph{A child of root eccentricity $M-1$.}
Here $M\ge2$. Write $q=M-1$ and $f_1=A_q-Q_1$. Since $k\le2M=A_M-A_q$, we have $0\le f_1\le f$. We need a vertex $w\in V$ of child depth $q$ from which all first exits at positive child attachments cost at least $2q-f_1$. If $f_1\le2q-2$, induction yields the bound $3q-1-f_1\ge2q-f_1$. Otherwise $2q-f_1\le1$, so any vertex in $V$ at child depth $q$ works. Such a vertex exists because positive attachments have depth one and, for $q=1$, we can take $y$. With $b=2q-f_1$ in Lemma~\ref{lem:lift}, the second term in the minimum in \eqref{eq:lift} is $M+1+b+f_1=3M-1$. Thus $w$ has parent depth $M$ and the required exit bound.

\emph{A core vertex or a smaller child.}
We show in both situations that $f=2M-2$ and every crossing of the branch of $\tau$ has both endpoints at depth $M$. If $y$ belongs to the core, the bound $2M+1-\dist_J(o,y)$ there and $Q(y)\ge2M$ force $y=\tau$ and $Q(y)=2M$. Hence $A_M-2M+2=2M$ and $f=2M-2$. Every crossing continuation at $\tau$ has length $2M$, since all are candidates. This includes the base $M=1$, when the core contains every vertex. If $y$ lies outside the core and $q\le M-2$, then for every crossing continuation
\[
 A_M-2M+2\le A_M-f\le Q(y)\le Q_1+k
 \le A_{M-2}+2M=A_M-2M+2 .
\]
Again $f=2M-2$ and $k=2M$. Since the continuation length is the sum of the two endpoint depths, the claim follows.

The branch has a blue neighbour. Take the red endpoint $w$ of one such crossing. Read any first-exit path from $w$ to a positive attachment $s$ backwards and consider the last edge entering this branch. Its blue endpoint has depth $M$. The segment from $s$ to this blue vertex has at least $M$ edges. Otherwise, prepending the unit arm to $s$ would yield a path shorter than the depth or a shortest path beginning with an arm to a blue vertex. Both are impossible by the depth definition and the tree choice. The entry edge brings the length to at least $M+1=3M-1-f$.

In both parts $w$ is in the ordinary red branch, which contains no positive attachment. Thus $w\in U$ and its tree path restores to a path of length $M$ from $\xi$ with all other vertices in $U$. A $w$--$\xi$ path in $G$ that first leaves $U$ at $\xi$ has length at least $M$ by root depth. If it first leaves elsewhere, its prefix already has length at least $3M-1-f\ge M+1$. This proves $\dist_G(w,\xi)=M$.
\end{proof}

The exit estimate allows us to measure distances to outside vertices through $\xi$. The next observation is purely metric.
\begin{lemma}\label{lem:replace}
Suppose $w\in U$ and an attachment $\xi$ satisfy $\dist_G(w,\xi)=M$. Assume every attachment is within distance $M$ of $\xi$ and every first-exit path from $w$ to an attachment other than $\xi$ has length at least $2M-K$, where $K\ge0$. Then for every $x\notin U$,
\[
0\le M+\dist_G(\xi,x)-\dist_G(w,x)\le K.
\]
\end{lemma}
\begin{proof}
The lower bound is the triangle inequality. On a shortest $w$--$x$ path let $s$ be the first vertex outside $U$. If $s=\xi$, the difference is zero. Otherwise the prefix has length at least $2M-K$. Replacing it by shortest paths from $w$ to $\xi$ and from $\xi$ to $s$, of total length at most $2M$, adds at most $K$ edges.
\end{proof}

We next use a lower bound $E$ on the eccentricity of $\xi$ to shorten directed returns. Often we take $E=\rho$, but later we will know more about the location of $\xi$.
\begin{corollary}\label{cor:saving}
Suppose the unit graph on $U$ has root eccentricity at most an integer $M$ with $2M\le d$. Take $d-M<E\le d$. If $\xi$ exists, assume every vertex in $U$ and every attachment is within distance $M$ of $\xi$ in $G$, and $\operatorname{ecc}_G(\xi)\ge E$. Then every $y\in U$ satisfies $Q(y)\le A_M-(2M+E-d-1)$.
\end{corollary}
\begin{proof}
Write $f=A_M-Q(y)$. If $f\ge2M-1$, the bound follows from $E\le d$. Otherwise Lemma~\ref{lem:exit} supplies $\xi,w$. Since $E>d-M\ge M$, a vertex $x$ with $\dist_G(\xi,x)\ge E$ lies outside $U$. Apply Lemma~\ref{lem:replace} with $K=(f-M+1)_+$, since $3M-1-f\ge2M-K$. It follows that $K\ge M+E-d>0$. Thus $f\ge2M+E-d-1$.
\end{proof}

Finally we transfer this saving to both root directions. Its size depends on $d-\rho$, which explains the division into ranges of the radius. The path lengths still include the actual arms used.
\begin{lemma}\label{lem:transfer}
Let $u=d-\rho$. Consider a rooted graph formed from a connected vertex set in $G$ and its attachments. Use the construction in Section~\ref{sec:root}, keeping all edges inside each retained component and recording every edge leaving it at its original endpoint. Suppose the root eccentricity is at most an integer $j\le d/2$.
\begin{enumerate}
\item If $j\ge4$ and $j-u\ge2$, each ordinary vertex in $\mathcal H$ has a return of length at most $A_j-(2j-u-3)$.
\item If $j\ge5$ and $j-u\ge3$, both root directions for each ordinary vertex in $\mathcal H$ and $\mathcal C^*$ have length at most $A_j-(2j-u-5)$. A selected positive return using an arm of length $w$ also satisfies both bounds $F_j-(2j-u-5)$ and $W_j(w)$ on the same path.
\end{enumerate}
Reversing all edges exchanges inputs and returns.
\end{lemma}
\begin{proof}
\emph{Returns in $\mathcal H$.}
For (i), the bounds $F_j$ and $2j$ suffice since $A_j-F_j=2j-1$ and $A_j-2j=j(j-1)\ge2j-3$. By Lemma~\ref{lem:rooted} only exterior components in ordinary red branches remain. Such a component has a unit child of root eccentricity at most $M=j-1$. The branch tree provides real paths of length at most $M$ from its first vertex to all vertices and attachments of the component. If a zero attachment exists it is this first vertex and has eccentricity at least $\rho$ in $G$. As $2M\le d$ and $M+\rho-d=M-u\ge1$, Corollary~\ref{cor:saving} with $E=\rho$ saves $2M-u-1=2j-u-3$ from $A_M$. Restoration adds at most $2j=A_j-A_M$, preserving the saving.

\emph{Both directions.}
We prove (ii) by induction on $j$. Write $b=2j-u-5$. Part (i) at $j-1$ applies to every $\mathcal H$ child, since $j-1\ge4$ and $j-1-u\ge2$. Thus each child minimum is at most $A_{j-1}-b$. In either construction an exterior blue input restores such a return after reversal, adding at most $2j$. The same estimate holds for an exterior return in any red branch in $\mathcal C^*$. In $\mathcal H$ this return already satisfies (i).

An exterior input in an ordinary red branch in $\mathcal H$ restores a child input and adds at most $j-1$. Even the bound $A_{j-1}$ on that input saves $j+1$ from $A_j$, enough if $j-u\le6$. This includes the base $j=5$. If $j-u\ge7$, then $j-1\ge5$ and $j-1-u\ge3$, so induction saves $b-2$ more and $j+1+b-2\ge b$. All remaining directions cost at most $F_j$ or $2j$ by Lemma~\ref{lem:rooted}.

For a positive return the same lemma supplies $W_j(w)$. If $w\ge2$, then $W_j(w)\le W_j(2)=F_j-(2j-3)\le F_j-b$. An arm endpoint uses its own arm of length at most $j$, and $F_j-j=(j-1)^2\ge b$. Any other positive return using a unit arm appends this arm to a minimum child return, also when the root has only one distinct neighbour. Its length is therefore at most $A_{j-1}-b+1=F_j-b$.
\end{proof}

We now follow a long path into the next rooted graph. Only bound $A_n$ is needed for an $\mathcal H$ return. In $\mathcal C^*$ a positive return may already be much shorter than $A_n$, so we compare it with $F_n$.

\begin{lemma}\label{lem:step}
Consider a rooted graph as in Lemma~\ref{lem:transfer}. Suppose its root has eccentricity at most $n$, where $n$ is an integer with $9\le n\le d/2$. Write $u=d-\rho$. Suppose $f\ge0$ and either $f\le2n-4$, or $n-u\ge4$ and $f\le3n-u-4$. Consider one of the following selected paths at $y$.
\begin{enumerate}
\item An $\mathcal H$ return of length at least $A_n-f$.
\item A $\mathcal C^*$ input or zero return of length at least $A_n-f$, or a positive return of length at least $F_n-f$.
\end{enumerate}
Then $y$ belongs to an exterior component. Its child has root eccentricity $n-1$, and before reversal the minimum $\mathcal H$ return at $y$ there is zero and has length at least $A_{n-1}-f$. In (i) the component lies in an ordinary red branch. The first vertex of that branch is the only zero attachment of the child, and every basic continuation there has length at least $2n-f$.
\end{lemma}
\begin{proof}
Let $\sigma=0$ for $f\le2n-4$ and $\sigma=n-u$ otherwise. At root bound $n-1$ we can deduct $\sigma$ from $A_{n-1}$ in both directions and from $F_{n-1}$ for positive returns. At bound $n-2$ we can deduct $\sigma$ from $A_{n-2}$ for $\mathcal H$ returns. For $\sigma=0$ these are the original bounds. Otherwise $(n-1)-u\ge3$ and $(n-2)-u\ge2$, so Lemma~\ref{lem:transfer}(ii) and (i), respectively, save $2n-u-7\ge\sigma$. These bounds apply also when the root eccentricity of the original graph or a child is smaller than expected.

First suppose the length is at least $A_n-f$. Since $f\le2n-4+\sigma$ and $f\le3n-4$, we have
\[
 A_n-f>\max\{2n,F_n-\sigma,A_{n-2}+2n-\sigma\}.
\]
Here $F_n=A_{n-1}+1$ and $A_{n-2}+2n=A_n-2n+2$. This excludes a core vertex and a root of eccentricity at most $n-1$. In a full-arm child restoration in the tree direction costs at most $A_{n-1}-\sigma+1=F_n-\sigma$. A positive child return restores within $F_{n-1}-\sigma+2n-2=F_n-\sigma$. In a main branch of $\mathcal H$ a zero child return also restores within $F_n-\sigma$, since only a unit arm remains. Thus in (i) only an ordinary red branch remains. In (ii) we have a blue input or a red return. In each case the path uses a zero child return and adds at most $2n$ to its length, so that return has length at least $A_{n-1}-f$. This exceeds $A_{n-2}-\sigma$.

Now consider a positive return in (ii). Since $F_n-f>2n$ and $F_n-f>F_{n-1}+1-\sigma$, we again exclude a core vertex and a smaller root eccentricity. An arm of length at least two would require a positive child return at the same attachment, with net increase one, contradicting the latter inequality. A unit arm adds exactly one to a zero child return. The length of this child return is therefore at least $F_n-f-1=A_{n-1}-f>A_{n-2}-\sigma$.

Thus in both cases the child root eccentricity is $n-1$. In (i) the child return reaches the first vertex of the ordinary red branch, the only possible zero attachment. Its length is at most $A_{n-1}$ and each basic continuation is available. Hence every such continuation has length at least $A_n-f-A_{n-1}=2n-f$.
\end{proof}

We use the preceding lemma to find a new farthest vertex. Suppose $p$ has eccentricity $r+k$ and $a(x)=\dist_G(p,x)$. In a rooted graph as in Lemma~\ref{lem:aux} suppose the ordinary vertices have depth $a(x)-k$. Use $\mathcal C^*$ before reversal, measuring the saving on inputs and zero returns from $A_r$, and on positive returns from $F_r$. On $Y$ these are precisely the savings on returns, zero inputs and positive inputs after reversal. The formulation also applies to $X$ when we measure distance from the other end of the axis.

\begin{lemma}\label{lem:descent}
Write $u=d-\rho$, $M=r-2$ and $C=\max\{r-3,2r-u-8\}$. Suppose the saving at $y$ on one of the specified paths is $\delta\le C+8$. Then the first child has root eccentricity $r-1$ and a minimum $\mathcal H$ return at $y$ of length at least $A_{r-1}-\delta$ before reversal. In this child $y$ lies in an exterior component $U$ of an ordinary red branch with first vertex $\chi$. Moreover,
\begin{enumerate}
\item $a(\chi)=k+2$. For every vertex or attachment $x$ of $U$, the tree path from $\chi$ to $x$ uses only edges of $G$ and has length $\dist_G(\chi,x)=a(x)-k-2\le M$.
\item There is a farthest vertex $w$ of $p$ in $U$ with $\dist_G(\chi,w)=M$. A shortest $\chi$--$w$ path lies in $U$ after $\chi$. Every first exit from $w$ at a different attachment has length at least $2M+C-\delta$.
\end{enumerate}
\end{lemma}
\begin{proof}
If $r-u\le5$, then $\delta\le r+5\le2r-6$. Hence Lemma~\ref{lem:step} applies with $f=\delta$ at $n=r,r-1$. If $r-u\ge6$, then $\delta\le2r-u$. For $n=r,r-1,r-2$ we have $n-u\ge4$ and $3n-u-4\ge3r-u-10\ge\delta$, so we may use the same lemma at all three levels.

At the first level use part (ii) and at the second use part (i). They yield the asserted first child and the branch of $\chi$. The unit child on $U$ has root eccentricity $M$, sole zero attachment $\chi$ and a minimum return of length at least $A_M-\delta$. Since the first child is a full-arm child, its depths are $a(x)-k-1$. In particular $a(\chi)=k+2$. The ordinary red branch contains no arm endpoint. Its tree path from $\chi$ to $x$ is real and has length $a(x)-k-2$, attaining the lower bound $a(x)-a(\chi)$ in $G$. This proves (i).

When $r-u\le5$, Lemma~\ref{lem:exit} applies on $U$ since $\delta\le2M-2$. It yields a vertex $w$ of depth $M$ whose other first exits have length at least $3M-1-\delta=2M+C-\delta$.

When $r-u\ge6$, we need the saving in one more child. Lemma~\ref{lem:step}(i) at $n=M$ yields a unit child of root eccentricity $M-1$ with a zero minimum return of length $A_{M-1}-f_1$. Its zero attachment is the first vertex of the parent branch. The branch tree reaches the component and its attachments within $M-1$ steps from this vertex, whose eccentricity in $G$ is at least $\rho$. As $M-1-u\ge1$, Corollary~\ref{cor:saving} with $E=\rho$ yields $f_1\ge2(M-1)-u-1$. Choose any vertex $w$ of depth $M-1$ there. Its first exits at positive attachments cost at least $M-2$ by their depth one. Lemma~\ref{lem:lift} with $b=M-2$ and $f=\delta$ yields depth $M$ on $U$ and bounds the other first exits from $U$ below by
\[
 2M-1+f_1-\delta\ge4M-u-4-\delta=2M+C-\delta .
\]

In both cases (i) yields a tree path from $\chi$ to $w$ of length at most $M$. Its length is at least the depth $M$ in the unit graph on $U$, since we can follow it after its last attachment, using a unit arm if necessary. Thus $a(w)=k+2+M=r+k$. Read backwards, this path cannot meet another attachment before $\chi$, since $2M+C-\delta\ge2M-8>M$. This proves (ii).
\end{proof}

When we minimize a saving over a family that includes vertices of $H$, their numerical lengths are at most $r$. They cannot attain a saving at most $C+8$, since $F_r-r=(r-1)^2>2r\ge C+8$.

\section{Odd diameter}\label{sec:odd}

Let $d=2r+1$. Write $A=A_r$, $F=F_r$, $L=2A+1$ and $B=B(d)=L+d=2(r+1)^2$. The aim of this section is to prove the following lemma. Its exceptional case will be settled in Section~\ref{sec:final} by contracting a cycle.

\begin{lemma}\label{lem:odd}
If $d=2r+1$ and $r+1\le\rho\le r+3$, then $\od(G)\le B(d)$ unless some edge has the property that every vertex is within distance $r$ of at least one of its ends.
\end{lemma}

We first compare the two outside paths with the distance allowed for their connection in $H$. We then show how an unsuccessful choice of the reference vertex leads to another choice. Throughout this section we use the reversal of $\mathcal C^*$ on $Y$.

\begin{lemma}\label{lem:odd-table}
Let $d=2r+1$ and $L=2A_r+1$. Use either $\mathcal H$ or $\mathcal C^*$ on $X$ and the reverse of $\mathcal C^*$ on $Y$. Measure a positive $X$ return and a positive $Y$ input from $F_r$ and all other paths from $A_r$. Except at the critical pair of gates the length before deducting the two savings is at most $L+T+K+4$. With both gates in $X$ the bound is $L+T+1$, reduced to $L+T-1$ for a zero return.
\end{lemma}
\begin{proof}
Both root eccentricities are at most $r$. Take $W=d$. Since $F_r+d=A_r+2$, the first term in \eqref{eq:sum} is at most $A_r+2$ and exceeds $A_r$ only for a positive $X$ return. The last term is at most $A_r$ on $X$ and $A_r+3+K$ on $Y$. Adding proves the bounds.
\end{proof}

The next sufficient condition also applies at small radii. Let $p$ have eccentricity $R=r+k$ with $k=2,3$ and let $q$ be a farthest vertex. In the partition of Section~\ref{sec:core} the critical edge is $uv=Q_{k-1}Q_k$ and the weights are $w_X=b-r-1$ and $w_Y=a-k$. When the retained suffixes meet the axis early, we can shorten all positive arms on $X$ to length one. This costs a little in the estimate for inputs, but now a real path to any positive attachment bounds a basic continuation by its own length.

\begin{lemma}\label{lem:middleforest}
Suppose $\rho\ge r+2$ and every retained $Y$ suffix is shortest and enters the axis by index $k+2$. When $k=3$, suppose also that each vertex with $b=r+2$ has eccentricity at least $r+3$. Then $\od(G)\le B$.
\end{lemma}
\begin{proof}
Keep the central subgraph and the construction on $Y$ unchanged. On $X$ identify the zero attachments as before, but use a pair of unit arms at every positive attachment. This preserves bridgelessness by the proof of Lemma~\ref{lem:aux} and cannot increase any depth. Use $\mathcal H$ with root bound $r$. In the central subgraph keep the original weights and take $W=d$, $K=0$, $T=2(k+2)\le10$.

For a noncritical pair apply Lemma~\ref{lem:join}. At a positive $X$ source gate $t$, deleting the unit arm and using $k-1-a(t)$ in place of $w_X(t)$ bounds the source contribution by $F-1+k-1-a(t)+d\le A+3$. At a positive $X$ target gate the contribution is at most $A-1+w_X(t)\le A+r-1$. A zero $X$ gate contributes at most $A$, and both $Y$ contributions are at most $F+1+d=A+3$ by \eqref{eq:sum}. These estimates also cover a central vertex, whose outside length is zero. Thus the total is at most $2A+r+2+T\le B$.

By \eqref{eq:critical} the route from $u$ to $v$ costs at most $m+T-1$ for any noncritical crossing. Since $m\le d$, a saving of $T-2$ on a return to $u$ suffices. Suppose such a return has length $A-f$ with $f\le T-3\le7$. By Lemma~\ref{lem:step} its ordinary red branch has first vertex $\xi$, with every basic continuation of length at least $2r-f$. The vertex $\xi$ lies outside the central subgraph, since positive attachments belong to main branches. Its ordinary root edge records an $X$ gate of $b=r+1$. Thus $b(\xi)=r+2$ by adjacency and the fact that every vertex of $X$ with $b=r+1$ is central. The unit child has zero attachment $\xi$ and minimum at least $A_n-f$, where $n=r-1$. The parent branch tree reaches the child component and its gates within $n$ steps from $\xi$. Since $3n-1-f\ge2n$, Lemmas~\ref{lem:exit} and~\ref{lem:replace} imply $\operatorname{ecc}_G(\xi)\le d-n=r+2$. This excludes $k=3$.

For $k=2$ we have $T=8$ and $f\le5$. Any noncritical crossing with $m\le d-6$ already suffices. Otherwise $u$ is the only zero $X$ gate, since any other would have a crossing of excess zero towards $q$. Choose $Z$ with $\dist_G(u,Z)\ge r+2$. A shortest $\xi$--$Z$ path avoids $u$ since its length is at most $r+2$. Stop at the first central vertex, if any. If none occurs, then $Z\in X$, since both endpoints of each crossing are central. Continue along a shortest $Z$--$q$ path, which avoids $u$ as $\dist_G(Z,u)+b(u)>d$. If the first crossing is $xy$ and $x$ is reached in $i$ steps from $Z$, then $b(y)=b(x)-1$. The crossing is noncritical and
\[
 d-5\le m=a(x)+b(x)-R\le 2(d-i)-r-R=2r-2i ,
\]
using $a(x)\le b(x)-r$ and $b(x)\le d-i$. Hence $i\le2$. Stopping at the first central vertex in either case and removing closed portions yields a real path in the outer unit graph from $\xi$ to a positive attachment, of length at most $r+4$. By Lemma~\ref{lem:rules} this supplies a basic continuation of length at most $r+4<2r-5\le2r-f$, a contradiction.
\end{proof}

We change the reference vertex, keeping the partition rule of Section~\ref{sec:core} and the depth bounds in Lemma~\ref{lem:aux}. We start at a centre. If a second choice is needed, the new reference vertex will be within two steps of that centre and will therefore have eccentricity at most $r+5$. This accounts for the range in the next lemma.

\begin{lemma}\label{lem:odd-obstacle}
Suppose $\rho\le r+3$ and $p$ has eccentricity $R=r+j$, where $1\le j\le5$. Fix an axis from $p$ to a farthest vertex $q$ and shortest-path trees containing the axis. Suppose some noncritical crossing has $m\le r+1$, with $m\le3$ required if $j\ge4$. If $\od(G)>B$, then $j\ge2$ and at least one of the following holds.
\begin{enumerate}
\item The vertex $p$ is not a centre, and some vertex of eccentricity at most $r+3$ is at distance $j+2$ from $p$.
\item With the given axis and trees, the construction $\mathcal C^*$ on $X$ has a blue branch $\mathcal B$ as in Lemma~\ref{lem:blue}, with first vertex $s$ and zero attachment $g$. We have $b(g)=r+1$, $a(g)=j-1$, and the tree path from $s$ to $z\in\mathcal B$ has length $b(z)-r-2$. Every walk of length at most five from $s$ avoiding $g$ stays in $\mathcal B$. For $j\le3$ we may replace five by seven. A neighbour $\chi$ of $s$ in $\mathcal B$ has $b(\chi)=r+3$, $\dist_G(g,\chi)=2$ and eccentricity at most $r+3$, with the latter bound relaxed to $r+4$ only for $j=5$.

For $j\le3$ there are also a connected vertex set $U$ with attachment $\chi$ and a vertex $w\in U$. The vertices and attachments $x$ of $U$ all lie in $\mathcal B$ and satisfy $b(x)=r+3+\dist_G(\chi,x)$. There is a shortest $\chi$--$w$ path of length $M=r-2$ lying in $U$ after $\chi$, and
\begin{equation}\label{eq:midexact}
 \dist_G(w,x)=M+\dist_G(\chi,x)\qquad(x\notin U).
\end{equation}
\end{enumerate}
\end{lemma}
\begin{proof}
Here $r-(d-\rho)\le2$, so $C=r-3$ in Lemma~\ref{lem:descent}. In particular $C+8=r+5$ and $2M+C=3M-1$ for $M=r-2$. Use $\mathcal C^*$ on $X$ and its reversal on $Y$. Let $\delta$ be the least saving on $Y$ as in Lemma~\ref{lem:odd-table}, including numerical lengths at central vertices. Write $u=Q_{j-1}$ and $v=Q_j$.

\emph{Suppose the given construction has $\delta\ge r+6$.}
Here $T=2R$ and $K=0$. For a noncritical pair with a gate in $Y$, Lemma~\ref{lem:odd-table} bounds the excess over $L$ by $2R+4-\delta\le r+8\le d$. At the critical pair the bound from \eqref{eq:critical} is $2A-\delta+2R+m-1$. The required inequality $\delta\ge2j+m-3$ follows from $r+6\ge\max\{r+4,10\}$ and the assumption on $m$.

Thus both gates of a pair at distance greater than $B$ belong to $X$. If $j=1$, then $c=0$ and $w=a$ on $X$. A zero return gives the bound $L+2R-1=B$. At a positive source gate $x$ we may replace $w(x)$ by $-a(x)$ in Lemma~\ref{lem:join}, saving at least two from $L+2R+1$. Hence $j\ge2$. Since $L+2R+1-B=2j$, the target input has length $A-f$ with $f\le2j-1\le9$. The target lies outside $H$, since the numerical lengths in $H$ are at most $r$. Lemma~\ref{lem:blue} supplies $\mathcal B,s,g$ and the asserted restriction on walks, since $2r-f\ge13$ and $2r-f\ge17$ for $j\le3$.

On $X$ the depth is $b-r-1$. Apply Lemma~\ref{lem:descent} to this input before reversal, using $b$ in place of $a$ and $k=r+1$. Indeed $\operatorname{ecc}_G(q)=d$, since otherwise the depth is at most $r-1$ and the input costs at most $A_{r-1}<A-f$. The ordinary root edge at the resulting vertex $\chi$ records $s$, the only vertex of depth one in the blue branch. Thus $s\chi$ is an edge. Since $b(g)=r+1$, $a(g)=j-1$ and $b(\chi)=r+3$, we have $\dist_G(g,\chi)=2$. The tree path from $s$ to any $z\in\mathcal B$ has length $b(z)-r-2$, equal to their distance.

The full-arm child is formed within $\mathcal B$, so $U$ and its attachments lie there. Lemma~\ref{lem:descent}(i) gives the stated distance identity. Every other first exit from $w$ has length at least $3M-1-f$. Write $e=(f-r+3)_+$. By Lemma~\ref{lem:replace}, $M+\dist_G(\chi,x)\le \dist_G(w,x)+e$ outside $U$, while the tree paths inside have length at most $M$. Hence $\operatorname{ecc}_G(\chi)\le d-M+e=r+3+e$. Since $e\le1$ and $e=0$ for $j\le4$, this proves (ii).

\emph{Suppose the given construction has $\delta\le r+5$.}
Keep $p$ fixed and minimize $\delta$ over all farthest vertices, axes and trees allowed in Lemma~\ref{lem:core}. Here and below we include all allowed rooted orientations and choices among tied paths in the minimum. Denote this minimum again by $\delta$. Every subsequent choice at $p$ still saves at least $\delta$ on $Y$. Lemma~\ref{lem:descent} supplies a new farthest vertex $q$ and an axis through $\xi=Q_{j+2}$. We now read $b,u,v,X,Y$ on this axis. Write $M=r-2$ and $e=(\delta-r+3)_+$. The vertices and attachments of the resulting component $U$ satisfy $a(x)=j+2+\dist_G(\xi,x)$. Thus $a(x)-M-\dist_G(\xi,x)=j+2-M$, six above the cut threshold. By Lemma~\ref{lem:replace}, $0\le M+\dist_G(\xi,x)-b(x)\le e$ outside $U$.

If $\delta<2j-2$, then $j\ge2$ and $\delta\le7$, so $e=0$. Consequently $\operatorname{ecc}_G(\xi)\le d-M=r+3$. If $p$ is a centre, then $j=2,3$ and Lemma~\ref{lem:tree} with $h=P=j+2$ yields $K=0$, $T=2(j+2)$. The eccentricity assumptions of Lemma~\ref{lem:middleforest} follow from $\rho=r+j$, a contradiction. Thus (i) holds.

\emph{Controlling a bypass and all other connections.}
It remains to consider $\delta\ge2j-2$. To preserve a short route around $uv$, take $P=j+2$ and $h=j$ in Lemma~\ref{lem:tree}. Thus we use a shortest-path tree in $G[Y]$ rooted at $v$, with $T=2j+4+e$ and $K=4+e$. Since $\delta\le r+5\le2r-6$, we have $e\le r-3$ and $2e\le\delta$. Thus Lemma~\ref{lem:odd-table} bounds the noncritical excess over $L$ by $\max\{T+1,T+K+4-\delta\}\le\max\{r+12,22\}\le d$.

Finally, take a shortest $p$--$v$ path $x_0,\ldots,x_\ell$ in $G-uv$, which exists since $G$ is bridgeless. A shortest path from $p$ in $G$ using $uv$ must traverse it from $u$ to $v$. A path avoiding $uv$ needs at least $i$ steps to reach $x_i$, and one using $uv$ in this direction needs at least $j$ steps to $v$ and at least $\ell-i$ more. The prefix of the chosen path and the axis to $v$ followed by the reversed suffix attain these two lengths as walks. Thus $a(x_i)=\min\{i,j+\ell-i\}$. Maximizing over $i$ yields $\lfloor(j+\ell)/2\rfloor\le R$, so $\ell\le2R+1-j$. On the suffix where the second term attains the minimum, $b(x_i)\le r+\ell-i$, hence $x_i\in Y$. On the prefix with $a(x_i)=i$, the difference $a-b$ cannot decrease. Thus the path crosses exactly once, at a noncritical edge. Replace its initial segment up to the last axis vertex $Q_\lambda$ in $X$ by the axis segment. The resulting $X$ prefix can be included in the tree from $p$. After the crossing, the segment to the axis followed by the reversed axis to $v$ is exactly the shortest tree path to $v$ in $G[Y]$. It costs no more than the original suffix. Thus going back from $u$ to $Q_\lambda$ and using this support to reach $v$ costs at most $(j-1-\lambda)+(\ell-\lambda)\le2R$. The critical pair therefore costs at most $2A+2R-\delta\le B$, a contradiction.
\end{proof}

\begin{proof}[Proof of Lemma~\ref{lem:odd}]
Write $\rho=r+k$. Suppose that $\od(G)>B$ and that for every edge some vertex has distance greater than $r$ from both ends. By Lemma~\ref{lem:choice} we can choose a centre $p$, a farthest vertex $q_0$ and shortest trees such that a noncritical crossing of excess at most $r+1$ has a support starting at $p$. Thus $p\in V(H)$. Lemma~\ref{lem:odd-obstacle} implies $k=2,3$ and only (ii) is possible. Keep its notation $\mathcal B,s,g,\chi,U,w,M$ and write $b_0=\dist_G(q_0,\cdot)$. The branch $\mathcal B$ misses $H$ since it contains neither a positive attachment nor the root.

Prepend $s\chi$ to any shortest $\chi$--$p$ path. Since $\dist_G(\chi,g)=2$ and $\dist_G(g,p)=k-1$, the resulting walk has length at most $k+2\le5$. It ends outside $\mathcal B$, so it must visit $g$. Thus $\dist_G(\chi,p)=k+1$, and every shortest $\chi$--$p$ path visits $g$ at its second step.

We will use $g$ as a second reference vertex. The next claim locates the vertices of small eccentricity relative to $g$.

\begin{claim}\label{cl:odd}
For every vertex $z$ we have
\begin{equation}\label{eq:near-g}
 \dist_G(g,z)\le2\ \text{if }\operatorname{ecc}_G(z)\le r+3,\qquad
 \dist_G(g,z)\le4\ \text{if }\operatorname{ecc}_G(z)\le r+4 .
\end{equation}
\end{claim}
\begin{proof}[Proof of the claim]
Write $b_w(z)=\dist_G(w,z)$. We first show that no vertex $z$ satisfies $\operatorname{ecc}_G(z)=b_w(z)=r+i$ for $i\in\{2,3\}$. Otherwise choose such a vertex with $i$ least. It lies outside $U$ since $b_0>r+3$ on $U$. By \eqref{eq:midexact}, $\dist_G(z,\chi)=i+2$. Hence a shortest $z$--$\chi$ path followed by the specified $\chi$--$w$ path forms an axis of length $r+i$.

Use the partition of Section~\ref{sec:core} from $z$ to $w$. For each vertex or attachment $x$ of $U$, since $b_0(x)=r+3+\dist_G(\chi,x)$ and $b_0(z)\le r+i$, we have
$\dist_G(z,x)-M-\dist_G(\chi,x)\ge3-i-M>i-2-r$.
By \eqref{eq:midexact} we may take $e=0$ and $h=P=i+2$ in Lemma~\ref{lem:tree}. Thus every retained suffix is shortest and meets the axis by index $i+2$. For $i=3$ the minimality of $i$ ensures that each vertex with $b_w=r+2$ has eccentricity at least $r+3$. Thus Lemma~\ref{lem:middleforest} applies with parameter $i$, a contradiction.

For $z\in\mathcal B$ the tree path through $s$ has length $b_0(z)-r-1\le\operatorname{ecc}_G(z)-r-1$. For $z\notin\mathcal B$ we have $z\notin U$, so $\dist_G(\chi,z)=b_w(z)-M$. This distance is at most four under the first hypothesis, since equality $b_w(z)=r+3$ was just excluded in that case. It is at most six under the second. Prepending $s\chi$ to a shortest $\chi$--$z$ path gives a walk of length at most seven leaving $\mathcal B$. It must visit $g$, which is two steps from $\chi$. This proves both bounds.
\end{proof}

We can now apply Lemma~\ref{lem:odd-obstacle} a second time once we find a suitable crossing. Write $\operatorname{ecc}_G(g)=r+j$. Since $p$ is a centre and $\dist_G(g,p)=k-1$, we have $k\le j\le2k-1\le5$. Take any axis from $g$ to a farthest vertex $q$ and write $u,v$ for its vertices at indices $j-1,j$. In particular $\dist_G(u,q)=r+1$. We find a short walk from $g$ to $q$ avoiding $uv$.

If $u\notin\mathcal B$, then $\dist_G(\chi,u)\ge3$. Otherwise a shortest $\chi$--$u$ path preceded by $s\chi$ would have to visit $g$, whereas $\dist_G(\chi,g)+\dist_G(g,u)=j+1\ge3$. Hence a shortest $\chi$--$q$ path avoids $u$, since the route through $u$ would cost at least $r+4>\operatorname{ecc}_G(\chi)$. Prepend $g,s,\chi$, which also avoids $u$. The walk has excess at most $2+(r+3)-(r+j)=5-j\le3$.

If $u\in\mathcal B$, its tree path from $s$ has length $b_0(u)-r-2\le j-2$ since $b_0(g)=r+1$. If $\dist_G(u,p)\le k-1$, appending a shortest $u$--$p$ path would yield a walk of length at most $j-2+k-1\le5$ leaving $\mathcal B$. It would have to visit $g$ after reaching $u$, which is impossible since $\dist_G(u,g)+\dist_G(g,p)>k-1$. Thus $\dist_G(u,p)\ge k$. A shortest $p$--$q$ path therefore avoids $u$ because $k+r+1>\operatorname{ecc}_G(p)$. Prepend a shortest $g$--$p$ path, which avoids $v$ since $k-1<j$. The excess is at most $(k-1)+(r+k)-(r+j)\le2$.

In either case the first crossing on the walk is noncritical and has excess at most three, since the two parts of the walk on either side of that edge bound the corresponding distances from $g$ and $q$. Apply Lemma~\ref{lem:odd-obstacle} at $g$. By Claim~\ref{cl:odd} no vertex of eccentricity at most $r+3$ can be at distance $j+2$ from $g$. We therefore obtain a second branch $\mathcal B'$ with vertices $s',g',\chi'$ in the roles of $s,g,\chi$.

We first prove $g\notin\mathcal B'$. Otherwise the tree path from $s'$ to $g$ has length $\dist_G(q,g)-r-2=j-2$. Consider $z=\chi$ and $z=p$ in turn. If $z\in\mathcal B'$, then
\[
 \dist_G(g',z)\le \dist_G(q,z)-r-1\le\operatorname{ecc}_G(z)-r-1=\dist_G(g,z),
\]
since $\operatorname{ecc}_G(\chi)=b_0(\chi)=r+3$ and $p$ is a centre. If $z\notin\mathcal B'$, append a shortest $g$--$z$ path to the tree path from $s'$ to $g$. This walk has length at most $j-2+2\le5$ and must visit $g'$ on the appended part. Again $\dist_G(g',z)\le \dist_G(g,z)$. Adding the two inequalities gives
$\dist_G(\chi,g')+\dist_G(g',p)\le 2+k-1=\dist_G(\chi,p)$.
Equality holds in both inequalities. Thus a shortest $\chi$--$p$ path visits $g'$ at its second step, forcing $g'=g$ contrary to $\dist_G(g,g')=j-1>0$.

Finally \eqref{eq:near-g} gives $\dist_G(g,\chi')\le2$ if $j\le4$ and $\dist_G(g,\chi')\le4$ if $j=5$. In both cases the edge $s'\chi'$ followed by a shortest $\chi'$--$g$ path forms a walk of length at most five leaving $\mathcal B'$. It must visit $g'$, so $\dist_G(\chi',g)=\dist_G(\chi',g')+\dist_G(g',g)=2+j-1=j+1$. This contradicts both bounds and completes the proof.
\end{proof}

\section{Even diameter}\label{sec:even}

In this section $d=2r$. We prove the following lemma for the two radii just above $r$. The same argument up to Lemma~\ref{lem:even-small} will suffice for all larger radii.

\begin{lemma}\label{lem:even}
If $d=2r$ and $r+1\le\rho\le r+2$, then $\od(G)\le 2r(r+1)$.
\end{lemma}

The difficulty is that a long return may lead to a vertex of eccentricity $r+2$. This vertex need not be a centre. We shall apply the same argument to \emph{both} ends of a long directed path. We obtain two vertices of eccentricity at most $r+2$ at distance four from each other. Their position will tell us how to choose a new reference vertex.

Take a reference vertex $p$ of eccentricity $R=r+t$, where $1\le t\le r$, and a farthest vertex $q$. Here $R$ need not equal $\rho$. Write $a=\dist_G(p,\cdot)$ and $b=\dist_G(q,\cdot)$. Use the partition $X=\{x:a(x)-b(x)\le t-r-2\}$ and $Y=V(G)\setminus X$ of Lemma~\ref{lem:core}. Thus $c=t-1$. By Lemma~\ref{lem:aux}, the depths outside the central subgraph are $b-r-1\le r-1$ on $X$ and $a-t\le r$ on $Y$. Use $\mathcal H$ on $X$ and the reversal of $\mathcal C^*$ on $Y$.

For a fixed choice, denote by $\delta$ the least saving on $Y$, measuring returns and zero inputs from $A_r$, and positive inputs from $F_r$. Thus we take the minimum over all paths selected for these three purposes, ignoring empty classes. We count a vertex of the central subgraph with its numerical length equal to its weight, so its restored length is zero. All savings are measured before restoration. As in Lemma~\ref{lem:join}, $K$ bounds the excess $\eta$ of a retained $Y$ route over its distance to $q$, and $T$ bounds $2\nu+\eta$ at its first meeting $Q_\nu$ with the axis. We may take $K=0$ and $T=2R$ for shortest-path trees.

Since $A_{r-1}=A_r-2r$, each path on $X$ leaves $2r$ steps for the connection even before we use any saving. We use the bound $W=2r-1$ from Section~\ref{sec:core} on the crossing excess.

Write $Z=\{z\in V(G):\operatorname{ecc}_G(z)\le r+2\}$. We first show that if the required orientation has not been obtained, changing the farthest vertex produces an axis passing through a vertex of $Z$ at a prescribed distance from $p$.

\begin{lemma}\label{lem:even-small}
Suppose $1\le t\le3$ or $p$ is a centre. Suppose also that some axis at $p$ has a noncritical crossing of excess at most $r$. If $\od(G)>2A_r$, then $t\le3$ and there is an axis from $p$ with $Q_{t+2}\in Z$ for which the trees can be chosen with $K=0$ and $T=2(t+2)$.
\end{lemma}
\begin{proof}
Use $s=0$ for $t\le3$ and $s=t$ for $t\ge4$. Every $X$ input and zero return has length at most $A_{r-1}-s$, and a positive return has length at most $F_{r-1}-s$. Indeed, for $s=0$ this follows from Lemma~\ref{lem:rooted}. For $t\ge4$ we have $R=\rho$, so $d-\rho=r-t$. Lemma~\ref{lem:transfer}(ii) at $j=r-1,r$ saves at least $R-7\ge t$ on $X$ and $R-5$ on $Y$, respectively. These bounds include the savings from $F_j$ on positive returns before reversal. They also hold for vertices of $H$ since $F_j-j=(j-1)^2\ge2r$.

\begin{claim}\label{cl:test}
Let $0\le b_0\le\min\{\delta,2r+s-2\}$. If some noncritical crossing of excess $m$ satisfies
\begin{equation}\label{eq:even-test}
 T+K+1\le2b_0,\qquad T+m-1\le2r+s+b_0,
\end{equation}
then the orientation has diameter at most $2A_r$.
\end{claim}
\begin{proof}[Proof of the claim]
Use $W=2r-1$ in \eqref{eq:sum}. At a source in $X$ the contribution is at most $F_{r-1}+W-s=A_{r-1}+2-s\le A_r-b_0$. At a target in $X$ it is at most $A_{r-1}-s$. On $Y$ the source contributes at most $A_r-b_0$, and the target at most $\max\{A_r+1,F_r+1+W+K\}-b_0=A_r+1+K-b_0$. Thus the first inequality suffices except at the critical pair. There both gates have weight zero, so the two outside lengths sum to at most $A_{r-1}+A_r-s-b_0$. Since $A_r-A_{r-1}=2r$, the second inequality and \eqref{eq:critical} complete the proof of the claim.
\end{proof}

With the specified axis and shortest-path trees, we have $T=2R$, $K=0$ and $m\le r$. For the two inequalities it suffices to have $b_0\ge R+1$ and $b_0\ge r+2t-1-s$, respectively. Hence $b_0=r+5$ suffices for $t\le3$, and $b_0=R+1$ for $t\ge4$. Both choices are at most $2r+s-2$. Since $\od(G)>2A_r$, the initial value of $\delta$ must be smaller than this choice of $b_0$.

Keep $p$ fixed and minimize $\delta$ over the farthest vertices, axes, trees and choices of rooted paths in our construction. We allow both the original shortest-path trees and the trees of Lemma~\ref{lem:tree}. The minimum exists since the savings are nonnegative integers. Denote it again by $\delta$. Thus $\delta\le r+4$ for $t\le3$, and $R-5\le\delta\le R$ for $t\ge4$. After any change of axis or trees at $p$, all selected paths on $Y$ still save at least $\delta$. Only this lower bound is carried over to the new orientation.

Let $P=t+2$ and $M=r-2$. With $C=\max\{r-3,2r-(d-\rho)-8\}$ as in Lemma~\ref{lem:descent}, we have $\delta\le C+8$. Indeed $C+8\ge r+5$, and for $t\ge4$ it is also at least $\rho=R$. Apply that lemma to a path attaining $\delta$. It yields a vertex $\xi$ with $a(\xi)=P$, a component $U$ and a farthest vertex $w$ in $U$. Follow a shortest path from $p$ to $\xi$ and then the specified path of length $M$ to $w$. Since $P+M=R$, this is a new axis.

Take $q=w$ and $K=(\delta-C)_+$. By Lemma~\ref{lem:replace} we have $M+\dist_G(\xi,x)\le b(x)+K$ outside $U$. On $U$ and its attachments, $a(x)-M-\dist_G(\xi,x)=P-M=\theta+6$. Lemma~\ref{lem:tree} with $h=P$ and $e=K$ therefore yields $T=2P+K$ with the stated $K$.

Use $b_0=\delta$ in Claim~\ref{cl:test}, which is allowed by minimality and the initial bound. There is a noncritical crossing since the critical edge is not a bridge. As its excess is at most $2r-1$, both inequalities in \eqref{eq:even-test} hold if
\[
 \min\{\delta,C\}=\delta-K\ge\max\{P+1,2P-2-s\}.
\]
For $t\ge4$ the right side is $t+3$, whereas $\delta\ge R-5$ and $C\ge R-8\ge t+3$. This is impossible. For $t\le3$ the right side is $2P-2\le8\le r-3\le C$. Hence $\delta<2P-2$ and $K=0$. Outside $U$ we now have $\dist_G(\xi,x)\le 2r-M=r+2$, and inside $U$ all tree distances from $\xi$ are at most $M$. Thus $Q_P=\xi\in Z$.
\end{proof}

\begin{proof}[Proof of Lemma~\ref{lem:even}]
Let $\rho=r+t$ with $t\in\{1,2\}$ and suppose $\od(G)>2A_r$. By Lemma~\ref{lem:choice} some centre $p$ satisfies the crossing hypothesis of Lemma~\ref{lem:even-small}. Use the new axis and trees supplied by that lemma. In this orientation $K=0$ and $T=2(t+2)\le8$. Choose an ordered pair at directed distance greater than $2A_r$. Call its vertices the source and the target.

\begin{claim}\label{cl:ends}
The target lies in $Y$. Either both ends lie in $Y$, or their gates are $Q_{t-1},Q_t$ in this order. At each end the minimum $\mathcal H$ return in a rooted graph of root eccentricity at most $r-1$ has length at least $A_{r-1}-8$.
\end{claim}
\begin{proof}[Proof of the claim]
For $W=2r-1$, the source terms in \eqref{eq:sum} on $X,Y$ are at most $A_{r-1}+2,A_r$, and the target terms at most $A_{r-1},A_r+1$, as in Claim~\ref{cl:test}. Since $2r>T+3$, a pair with an end in $X$ must use the critical gates. In this case \eqref{eq:critical} costs at most $T+2r-2$, so the two savings from $A_{r-1},A_r$ sum to at most $T-3$. When both ends are in $Y$, the bound before deducting the savings is $2A_r+T+1$, so their sum is at most $T$. Here the equality $F_r+1+W=A_r+1$ is important. It keeps each saving at most $8\le r-3$ even when $r=11$.

Neither end lies in $H$, where the numerical length is at most $r$. At a source in $X$ the return already has the required length in $\mathcal H$. For an end in $Y$, consider $\mathcal C^*$ before reversal. The source uses a blue input and the target a red return. Indeed, since $A_r-8>\max\{2r,F_r\}$, an input of length at least $A_r-8$ must lie in a blue branch, and a zero return of length at least $A_r-8$ must lie in a red branch. If the return at the target is positive, its length is at least $F_r-8>2r$, so the target lies outside the core. If it belonged to a blue branch, its return would follow the blue tree from the attachment to the root. Since every blue branch is ordinary, this return would end with an ordinary root edge and would therefore be zero, a contradiction. Lemma~\ref{lem:descent} now supplies the required $\mathcal H$ return in the first child, before any reversal.
\end{proof}

For each end, call the connected set of $G$ used to form its rooted graph in Claim~\ref{cl:ends} its \emph{parent component}. On $X$ this is a component of $G-V(H)$. On $Y$ it is a component outside the core of the original rooted graph, in which we measure the \emph{outer depth}. Write $M=r-2$. At each end apply Lemma~\ref{lem:step} with $n=r-1$ and $f=8$. The ordinary red branch obtained has first vertex $\chi$, and all basic continuations at $\chi$ have length at least $2(r-1)-8>8$. The minimum return in the unit child has length at least $A_M-8$, and the child component and attachments are within $M$ of $\chi$ along the branch tree. As $3M-1-8\ge2M$, Lemmas~\ref{lem:exit} and~\ref{lem:replace} supply a vertex $w$ with $\dist_G(w,z)=M+\dist_G(\chi,z)$ outside this component. Therefore $\dist_G(\chi,z)\le 2r-M=r+2$ for every $z$ outside the component. Inside, the tree bound is $M$. Thus $\chi\in Z$. For $z\in Z$ outside the component we also have $\dist_G(w,z)\le r+2$, so $\dist_G(\chi,z)\le r+2-M=4$.

Denote these two first vertices by $\chi_s,\chi_v$ and the actual attachments on their ordinary root edges by $s,v$, respectively. These are the endpoints recorded on those edges, which need not be the gates of the original directed paths. Each $\chi$ is interior to its parent component, since it belongs to an ordinary branch. In particular, $v$ is a red vertex of outer depth one in $Y$, so $a(v)=t+1$.

\begin{claim}\label{cl:separate}
There are a vertex set $B$ and a vertex $g\notin B$ with $a(g)=t$ such that $s$ and the source parent component lie in $B$, whereas $v$ and the target parent component lie outside $B$. Every walk from $s$ of length at most six avoiding $g$ stays in $B$.
\end{claim}
\begin{proof}[Proof of the claim]
For a source in $Y$ take the blue branch $B$ in Lemma~\ref{lem:blue}. It contains the source parent component and its attachments. Its only vertex of outer depth one is $s$. The actual zero attachment $g$ on its root edge has $a(g)=t$. The target parent component and $v$ are outside $B$ since they are red in the same rooted graph or belong to a different component of $G-V(H)$. Here $B$ contains no vertex of $H$. The bound on walks follows from $2\cdot6+1=13<2r-8$.

For a source in $X$ take $B=X$ and $g=Q_t$. Since $s$ has weight zero, $a(s)=t-1$. If a walk avoiding $g$ first leaves $X$ at step $i\le6$ along $xy$, then this crossing is noncritical. We have $a(x)\le t+i-2$, $a(y)\le t+i-1$ and $b(y)\le a(y)+r+1-t\le r+i$. Its excess is at most $2i-1$. By \eqref{eq:critical} we can therefore join the critical gates in at most $T+2i-2\le18\le2r$ steps. Together with the outside length bounds $A_{r-1},A_r$ this contradicts the choice of the ordered pair.
\end{proof}

\begin{claim}\label{cl:two}
We have $\dist_G(\chi_s,\chi_v)=4$ and $\dist_G(g,z)\le2$ for every $z\in Z$.
\end{claim}
\begin{proof}[Proof of the claim]
A path of length at most four from either $\chi$ out of its parent component must start with the recorded edge. Indeed a second ordinary root edge would be a continuation of length one. If the first attachment reached after $i\le4$ steps is positive, its depth is at most $1+i$ via $\chi$, and it lies in a main branch. Lemma~\ref{lem:rules} then supplies a continuation of length at most $i+(1+i)-1\le8$. If the first attachment is zero and $i>1$, its predecessor is a different root neighbour. It lies outside the branch of $\chi$, so the same lemma bounds a continuation by $(i-1)+1\le4$. Both bounds are impossible.

A shortest $\chi_s$--$\chi_v$ path has length at most four since the two parent components are disjoint. It starts through $s$ and ends through $v$. The segment from $s$ to $v$ must visit $g$ by Claim~\ref{cl:separate}. Since $s\in B$, $g,v\notin B$ and $a(v)=t+1\ne a(g)$, this segment has length at least two. Thus the distance is four.

If $z\in Z\setminus B$, a shortest $\chi_s$--$z$ path has length at most four and starts through $s$. Its remaining part visits $g$, so $\dist_G(g,z)\le2$. If $z\in Z\cap B$, the same argument from $\chi_v$ yields a $v$--$z$ path of length at most three. We also have a walk from $s$ to $z$ in $B$ of length at most three. Indeed, for a blue branch use its tree path of length $a(z)-t-1\le3$ since $a(z)\le a(v)+3$. For $B=X$, we have $b(z)\le r+2$ and hence $a(z)\le t$. The walk through $p$ along shortest paths in $X$ has length at most $2t-1\le3$. Appending the path from $z$ to $v$ produces a walk of length at most six leaving $B$. It must visit $g$ on the latter part, and $g\ne v$. Thus $\dist_G(z,g)\le2$ also in this case.
\end{proof}

Take the first neighbour $h$ of $p$ on a shortest $p$--$g$ path. Write $\operatorname{ecc}_G(h)=r+j$. Since $p$ is a centre, $t\le j\le t+1\le3$. By Claim~\ref{cl:two}, every $z\in Z$ satisfies $\dist_G(h,z)\le(t-1)+2\le j+1$.

Take any axis $Q'$ from $h$ to a farthest vertex $q'$. Its critical edge has ends $Q'_{j-1},Q'_j$. Any two vertices within one step of this edge are at distance at most three. Hence one of $\chi_s,\chi_v$, say $z$, is at distance at least two from both ends. A shortest $h$--$z$ path avoids $Q'_j$, since otherwise it has length at least $j+2$. A shortest $z$--$q'$ path avoids $Q'_{j-1}$, since otherwise it has length at least $2+r+1>r+2$. The two paths together avoid the critical edge and have length at most $(j+1)+(r+2)$. Their first crossing therefore has excess at most three. Applying Lemma~\ref{lem:even-small} at $h$ now yields a vertex of $Z$ at distance $j+2$ from $h$, a contradiction.
\end{proof}

\section{Proof of Theorem~\ref*{thm:main}}\label{sec:final}

We use the following prescribed-root form of the radius theorem of Chv\'atal and Thomassen~\cite{CT}. Dankelmann, Morgan and Rivett-Carnac~\cite[Theorem~3]{DMR} stated this form explicitly and used it after contracting a subgraph to obtain an oriented diameter bound in terms of connected distance domination. Here the root will be a centre or a contracted cycle.

\begin{theorem}[Chv\'atal and Thomassen]\label{thm:ct}
Let $J$ be a connected bridgeless multigraph and $o$ a specified vertex with eccentricity at most $n$. There is a strong orientation in which, for every vertex $x$, both distances from $o$ to $x$ and from $x$ to $o$ are at most $n(n+1)$.
\end{theorem}

\begin{proof}[Proof of Theorem~\ref{thm:main}]
We construct a strong orientation of diameter at most $B(d)$.

\emph{Even diameter.} Let $d=2r$. For $\rho=r$, Theorem~\ref{thm:ct} bounds directed distances to and from a centre by $A_r$. For $\rho=r+1,r+2$, use Lemma~\ref{lem:even}. For $\rho\ge r+3$, apply Lemma~\ref{lem:even-small} at the centre supplied by Lemma~\ref{lem:choice}. Its conclusion under $\od(G)>2A_r$ is impossible since $Z$ is empty. Thus $\od(G)\le 2A_r=B(d)$.

\emph{Odd diameter.} Let $d=2r+1$ and $L=2A_r+1$, so $B(d)=L+d$. For $\rho\le r+3$, Lemma~\ref{lem:odd} leaves only the case of an edge $uv$ with every vertex within $r$ of $\{u,v\}$. Since $uv$ is not a bridge, take a shortest $u$--$v$ path $v_0,\ldots,v_\ell$ in $G-uv$. A path stopped on first reaching $\{u,v\}$ avoids $uv$. Since every subpath of the chosen path is shortest in $G-uv$, the distance in $G$ from $v_i$ to $\{u,v\}$ is $\min\{i,\ell-i\}$. Thus $\lfloor\ell/2\rfloor\le r$.

Orient the resulting cycle cyclically and contract it to a root, deleting loops. A bridge of the quotient would separate $G$, and the root has eccentricity at most $r$. By Theorem~\ref{thm:ct} both directed root distances can be bounded by $A_r$. On restoring the cycle, we can join the actual attachment vertices along it in at most $\ell\le2r+1$ steps. Thus $\od(G)\le2A_r+2r+1<B(d)$.

Finally let $\rho=r+t+1$ with $3\le t\le r$. Choose the axis by Lemma~\ref{lem:choice} and shortest-path trees on both sides. Then $T=2\rho$, $K=0$ and $c=t$. A noncritical crossing with $m\le r+1$ in \eqref{eq:critical} supplies a directed $Q_t$--$Q_{t+1}$ path of length at most $2\rho+r$. Use $\mathcal H$ on $X$ and reversed $\mathcal C^*$ on $Y$.

Since $d-\rho=r-t$, Lemma~\ref{lem:transfer}(ii) at $j=r$ saves at least $\gamma=r+t-5$ on each path with the bounds of Lemma~\ref{lem:odd-table}. Central vertices also satisfy these estimates since $r\le F_r-\gamma$. Outside the critical pair, Lemma~\ref{lem:odd-table} bounds the excess over $L$ by $2\rho+4-2\gamma=16\le d$. At the critical pair both gates have weight zero, so the total is at most $2A_r-2\gamma+2\rho+r=L+r+11\le B(d)$.

The constructions for even and odd diameter in~\cite{CT} and~\cite[Section~2]{KLW}, respectively, yield $f(d)\ge B(d)$. This proves the theorem.
\end{proof}

\section*{Concluding remark}

By refining the arguments in Sections~\ref{sec:exit}--\ref{sec:even} and treating several radii separately, we can extend the conclusion of Theorem~\ref{thm:main} to every $d\ge13$. The additional case analysis is lengthy, especially when $d=13$ and the radius is $8$ or $9$. We do not present the details here.

Our method is best suited to graphs of large diameter. For example, in the proof of Lemma~\ref{lem:even}, every path from $w$ that first leaves the component at an attachment other than $\chi$ has length at least $3M-9$, whereas $w$ can reach that attachment through $\chi$ in at most $2M$ steps. Since $M=r-2$, the inequality $3M-9\ge2M$ holds precisely when $r\ge11$. For smaller diameters, these bounds alone no longer tell us which route is shorter. The way in which the components meet the central subgraph can then lead to more complicated configurations. We do not expect that sharpening the present estimates alone will settle whether $f(d)=\lceil d^2/2\rceil+d$ for every $d\ge4$.

\section*{Acknowledgements}
\vskip 2mm
Chen is supported by National Key R\&D Program of China under grant number 2024YFA1013900 and NSFC under grant number 12471327. 
\vskip 5mm

\section*{AI Declaration}

This paper builds on our earlier joint work with Ai and others~\cite{Ai}, in which we proved that $f(d)\le\lceil d^2/2\rceil+d+18$ for every $d\ge2$. As we sought to remove the additive term $18$, ChatGPT (OpenAI) helped us develop the proof of Lemma~\ref{lem:exit}. The key step was to find a single vertex $w$ from which all first-exit paths ending at an attachment other than $\xi$ satisfy a common lower bound on their lengths. Combining this lemma with our observation on the radius and diameter, we obtained the required bounds for large radii. For smaller radii, we developed separate arguments for odd and even diameters. In particular, we asked ChatGPT to look for a unified proof for the radii $r+1$ and $r+2$ when $d=2r$. The resulting proof of Lemma~\ref{lem:even} uses both ends of a long directed path to choose a new reference vertex. These arguments led to the exact value of $f(d)$ for every $d\ge22$.

We take full responsibility for the mathematical content and correctness of the paper.

{\small
\begin{thebibliography}{99}
\setlength{\itemsep}{3pt plus 1pt minus 1pt}
\setlength{\parskip}{0pt}
\bibitem{ACF}
J.~Ai, B.~Chen and Y.~Feng, An Erd\H{o}s--Pach--Pollack--Tuza theorem for oriented diameter, \emph{arXiv preprint \href{https://arxiv.org/abs/2611.03169}{\mbox{arXiv:2611.03169}}}, 2026.

\bibitem{Ai}
J.~Ai, Y.~Chen, Y.~Feng, H.~Lei, J.~Lin, Z.~Ren, X.~Wang and R.~Zheng, An asymptotically tight bound on oriented diameter, \emph{arXiv preprint \href{https://arxiv.org/abs/2610.09648v1}{\mbox{arXiv:2610.09648v1}}}, 2026.

\bibitem{AFLR}
J.~Ai, Y.~Feng, H.~Lei and Z.~Ren, The asymptotic maximum oriented diameter of graphs, \emph{arXiv preprint \href{https://arxiv.org/abs/2610.04660}{\mbox{arXiv:2610.04660}}}, 2026.

\bibitem{ALR}
J.~Ai, H.~Lei and Z.~Ren, A quadratic upper bound for the maximum oriented diameter with leading constant~1, \emph{Journal of Graph Theory} (2026), \href{https://doi.org/10.1002/jgt.70123}{Early View}, 1--13.

\bibitem{Babu}
J.~Babu, D.~Benson, D.~Rajendraprasad and S.~N.~Vaka, An improvement to Chv\'atal and Thomassen's upper bound for oriented diameter, \emph{Discrete Applied Mathematics} \textbf{304} (2021), 432--440.

\bibitem{BauDankelmann2015}
S.~Bau and P.~Dankelmann, Diameter of orientations of graphs with given minimum degree, \emph{European Journal of Combinatorics} \textbf{49} (2015), 126--133.

\bibitem{ChenChang2023}
B.~Chen and A.~Chang, Oriented diameter of graphs with given girth and maximum degree, \emph{Discrete Mathematics} \textbf{346} (2023), no.~4, article~113287.

\bibitem{CLWZ}
Y.~Chen, J.~Lin, X.~Wang and R.~Zheng, An asymptotically tight bound on oriented diameter, \emph{arXiv preprint \href{https://arxiv.org/abs/2610.05061}{\mbox{arXiv:2610.05061}}}, 2026.

\bibitem{CT}
V.~Chv\'atal and C.~Thomassen, Distances in orientations of graphs, \emph{Journal of Combinatorial Theory, Series B} \textbf{24} (1978), no.~1, 61--75.

\bibitem{CochranWang2026}
G.~Cochran and Z.~Wang, On the oriented diameter of graphs with given minimum degree, \emph{Journal of Graph Theory} (2026), \href{https://doi.org/10.1002/jgt.70099}{Early View}, 1--14.

\bibitem{DankelmannGuoSurmacs2018}
P.~Dankelmann, Y.~Guo and M.~Surmacs, Oriented diameter of graphs with given maximum degree, \emph{Journal of Graph Theory} \textbf{88} (2018), no.~1, 5--17.

\bibitem{DMR}
P.~Dankelmann, J.~Morgan and E.~Rivett-Carnac, The oriented diameter of graphs with given connected domination number and distance domination number, \emph{Graphs and Combinatorics} \textbf{40} (2024), \href{https://doi.org/10.1007/s00373-023-02741-w}{article~18}.

\bibitem{FengEtAl2026}
Y.~Feng, H.~Lei, X.~Lian and Z.~Ren, An improved upper bound for oriented diameter of graphs with diameter~$4$, \emph{arXiv preprint \href{https://arxiv.org/abs/2609.29526}{\mbox{arXiv:2609.29526}}}, 2026.

\bibitem{FominEtAl2004}
F.~V.~Fomin, M.~Matamala, E.~Prisner and I.~Rapaport, AT-free graphs: linear bounds for the oriented diameter, \emph{Discrete Applied Mathematics} \textbf{141} (2004), nos.~1--3, 135--148.

\bibitem{FominMatamalaRapaport2004}
F.~V.~Fomin, M.~Matamala and I.~Rapaport, Complexity of approximating the oriented diameter of chordal graphs, \emph{Journal of Graph Theory} \textbf{45} (2004), no.~4, 255--269.

\bibitem{GeLiuWang2025}
Y.~Ge, X.~Liu and Z.~Wang, On the oriented diameter of near planar triangulations, \emph{Discrete Mathematics} \textbf{348} (2025), no.~5, article~114406.

\bibitem{G}
G.~Gutin, Minimizing and maximizing the diameter in orientations of graphs, \emph{Graphs and Combinatorics} \textbf{10} (1994), 225--230.

\bibitem{KurzLatsch2012}
S.~Kurz and M.~L\"atsch, Bounds for the minimum oriented diameter, \emph{Discrete Mathematics \& Theoretical Computer Science} \textbf{14} (2012), no.~1, 109--140.

\bibitem{KLW}
P.~K.~Kwok, Q.~Liu and D.~B.~West, Oriented diameter of graphs with diameter~3, \emph{Journal of Combinatorial Theory, Series B} \textbf{100} (2010), no.~3, 265--274.

\bibitem{LinWangYou2026}
J.~Lin, X.~Wang and L.~You, An improved upper bound on the oriented diameter of graphs with diameter~$4$, \emph{arXiv preprint \href{https://arxiv.org/abs/2605.11667v2}{\mbox{arXiv:2605.11667v2}}}, 2026.

\bibitem{LinYou2026}
J.~Lin and L.~You, Oriented diameter of graphs with diameter~$4$ and given edge girth, \emph{Discrete Applied Mathematics} \textbf{391} (2026), 413--431.

\bibitem{Liu2026}
X.~Liu, Improved bounds on the oriented diameter of planar triangulations, \emph{arXiv preprint \href{https://arxiv.org/abs/2608.19089}{\mbox{arXiv:2608.19089}}}, 2026.

\bibitem{P}
J.~Plesn\'ik, Remarks on diameters of orientations of graphs, \emph{Acta Mathematica Universitatis Comenianae} \textbf{46--47} (1985), 225--236.

\bibitem{Robbins}
H.~E.~Robbins, A theorem on graphs, with an application to a problem of traffic control, \emph{The American Mathematical Monthly} \textbf{46} (1939), no.~5, 281--283.

\bibitem{LS}
L.~\v{S}olt\'es, Orientations of graphs minimizing the radius or the diameter, \emph{Mathematica Slovaca} \textbf{36} (1986), 289--296.

\bibitem{Surmacs2017}
M.~Surmacs, Improved bound on the oriented diameter of graphs with given minimum degree, \emph{European Journal of Combinatorics} \textbf{59} (2017), 187--191.

\bibitem{Wang}
X.~Wang, Oriented diameter and radius of triangulations, \emph{Annals of Applied Mathematics} \textbf{41} (2025), 484--491.

\bibitem{WC}
X.~Wang and Y.~Chen, Optimal oriented diameter of graphs with diameter~3, \emph{Journal of Combinatorial Theory, Series B} \textbf{155} (2022), 374--388.

\bibitem{WangChen2025}
X.~Wang and Y.~Chen, Oriented diameter of graphs with given domination number, \emph{arXiv preprint \href{https://arxiv.org/abs/2506.15997}{\mbox{arXiv:2506.15997}}}, 2025.

\bibitem{WangEtAl2021}
X.~Wang, Y.~Chen, P.~Dankelmann, Y.~Guo, M.~Surmacs and L.~Volkmann, Oriented diameter of maximal outerplanar graphs, \emph{Journal of Graph Theory} \textbf{98} (2021), no.~3, 426--444.
\end{thebibliography}}
\end{document}